\PassOptionsToPackage{sort}{natbib}
\documentclass[preprint,11pt,authoryear]{elsarticle}
\usepackage[margin=1in]{geometry}
\usepackage[T1]{fontenc}
\usepackage{lmodern}
\usepackage{microtype}
\usepackage{amsmath,amssymb,amsthm,mathtools}
\usepackage{booktabs}
\usepackage{graphicx}
\usepackage{xcolor}
\usepackage{tikz}
\usetikzlibrary{arrows.meta,positioning}
\usepackage{algorithm}
\usepackage{algpseudocode}
\usepackage{enumitem}
\usepackage{longtable}
\usepackage[colorlinks=true,linkcolor=blue!50!black,citecolor=blue!50!black,urlcolor=blue!50!black]{hyperref}
\usepackage[capitalize,nameinlink]{cleveref}

\newtheorem{theorem}{Theorem}
\newtheorem{proposition}[theorem]{Proposition}
\newtheorem{lemma}[theorem]{Lemma}
\newtheorem{corollary}[theorem]{Corollary}
\theoremstyle{definition}
\newtheorem{definition}[theorem]{Definition}
\newtheorem{assumption}{Assumption}
\theoremstyle{remark}
\newtheorem{remark}[theorem]{Remark}

\newcommand{\N}{\mathcal{N}}
\newcommand{\D}{\mathcal{D}}
\newcommand{\E}{\mathbb{E}}
\newcommand{\Pb}{\mathbb{P}}
\newcommand{\R}{\mathbb{R}}
\newcommand{\avail}{\mathcal{A}}
\newcommand{\lo}{\underline{\rho}}
\newcommand{\wait}{\mathsf{w}}
\newcommand{\bail}{\mathsf{b}}
\newcommand{\cw}{c_{\wait}}
\newcommand{\Vnom}{V_{\mathrm{nom}}}
\newcommand{\U}{\mathcal{U}}

\journal{Machine Learning with Applications}

\usepackage{lineno}
\newcommand*\patchAmsMathEnvironmentForLineno[1]{%
  \expandafter\let\csname old#1\expandafter\endcsname\csname #1\endcsname
  \expandafter\let\csname oldend#1\expandafter\endcsname\csname end#1\endcsname
  \renewenvironment{#1}{\linenomath\csname old#1\endcsname}{\csname oldend#1\endcsname\endlinenomath}}%
\newcommand*\patchBothAmsMathEnvironmentsForLineno[1]{%
  \patchAmsMathEnvironmentForLineno{#1}\patchAmsMathEnvironmentForLineno{#1*}}%
\AtBeginDocument{%
  \patchBothAmsMathEnvironmentsForLineno{equation}%
  \patchBothAmsMathEnvironmentsForLineno{align}%
  \patchBothAmsMathEnvironmentsForLineno{multline}%
  \patchBothAmsMathEnvironmentsForLineno{gather}}
\makeatletter
\def\ps@pprintTitle{\let\@oddhead\@empty\let\@evenhead\@empty\def\@oddfoot{\hfil\thepage\hfil}\let\@evenfoot\@oddfoot}
\makeatother
\begin{document}

\begin{frontmatter}

\title{When Options May Disappear: Robust Planning and Learning with Stochastic Action Sets}

\author{Nadir Farhi\corref{cor1}}
\ead{nadir.farhi@univ-eiffel.fr}
\cortext[cor1]{Corresponding author.}
\affiliation{organization={Cosys-Grettia, Univ Gustave Eiffel},
            city={Marne-la-Vall\'ee},
            postcode={F-77454},
            country={France}}

\begin{abstract}
In many control problems, some actions may be unavailable when a decision is made, because a road is closed, a communication link is down or a machine is out of order. Markov decision processes with stochastic action sets model this randomness, but they assume that the probabilities of availability are known, and their optimal policies can rely on options that fail precisely when they are needed. We propose a robust version of these models, in which the availability of a limited number of options may be worse than estimated. We show that robust optimal policies keep a simple ranking form and are computed exactly by dynamic programming, that additional or more reliable options always have value, and that the robust value is a guaranteed cost. This guarantee extends to availabilities estimated from data and to degradations limited over a whole episode. We derive learning algorithms that exploit the observed action sets, with convergence and finite-sample guarantees. On a standard road network, robust policies markedly reduce the tail of travel and evacuation times under disruptions, at a small cost in normal conditions.
\end{abstract}

\begin{keyword}
Stochastic action sets \sep Robust Markov decision processes \sep Reinforcement learning \sep Q-learning \sep Route guidance \sep Evacuation
\end{keyword}

\end{frontmatter}

\section{Introduction}
\label{sec:intro}

\paragraph{Context and motivation}
\enlargethispage{-2\baselineskip}Reinforcement learning (RL) and dynamic programming usually assume that the set of actions available at a state is fixed, so that whatever the agent decides, it can execute. Many real systems violate this assumption routinely. A driver approaching an intersection may find a road closed by an incident, flooding or road works. During an evacuation, exits and bridges are blocked by the very hazard that triggered it. Similar situations arise when a packet finds its next hop down, or when a job finds its preferred machine out of order. In each case the decision maker discovers which options exist only when it reaches the decision point, and must choose among them. The cost of a decision then depends not only on where it leads, but also on how many usable options are left there. A state with a single way forward is fragile, and a state with several good ways forward is not, even if it looks slightly worse on paper. This paper is about computing and learning policies that value this kind of flexibility, when the probabilities of failure are themselves uncertain.

Markov decision processes with stochastic action sets (SAS-MDPs) \citep{boutilier2018sas} provide the right starting point. At each decision, a random subset of actions is available, and the agent observes it before choosing. Under an independent availability law, \citet{boutilier2018sas} showed that optimal policies are \emph{decision lists}, which rank actions once and then take the best available one, and \citet{chandak2020sas} extended policy-gradient methods to the same model. These methods optimise the expected cost for a known availability law. In safety-critical systems, availability probabilities are estimated from scarce records of rare events, and they are typically optimistic during storms, regional incidents or cascading failures, precisely when they matter. Operators of such systems already reason with robust criteria, such as the $N$-$k$ contingency criterion of network reliability, which requires operation to survive the loss of any $k$ elements. A risk-neutral SAS policy gives no such guarantee if an option is less reliable than estimated.

\paragraph{Our approach}
We introduce a \emph{robust} SAS-MDP in which the availability law is only partially trusted. At each decision, an adversary may lower the availability probability of at most $\Gamma$ of the current options from a nominal value $\rho$ to a pessimistic value $\lo$. This budgeted ambiguity set, inspired by the price of robustness of \citet{bertsimas2004price}, has a direct operational reading, keeps the decision-list structure, and leads to an exact robust Bellman operator. It contains the risk-neutral SAS-MDP ($\Gamma=0$) and the pure $\Gamma$-removal criterion of $N$-$k$ security ($\rho=1$, $\lo=0$) as extreme cases. All results are stated for general finite SAS-MDPs and illustrated on road route guidance and evacuation.

\paragraph{A worked example}
\Cref{fig:motivation} shows the smallest network in which the three criteria disagree. A traveller at $o$ must reach $d$, either through $u$, which has a single exit of cost $2$, or through $v$, which can reach $d$ directly at cost $2.2$ or through $w$ at cost $1+2$. Every link is available with probability $0.7$ at each visit, independently of the others, and a traveller who finds no useful link waits (cost $2$) and observes a fresh draw. With all links available, the route through $u$ is shorter ($4.0$ against $4.2$). With random availability, the value of $u$ becomes $2+\frac{0.3}{0.7}\cdot2=2.86$, because the traveller pays on average $0.43$ waits for the single exit. The value of $v$ is only $2.78$, because when the direct link is closed the detour through $w$ is usually open. The second option at $v$ acts as insurance and makes the nominally longer route the better one. Under the robust criterion with $\Gamma=1$ and $\lo=0.35$, the adversary halves the availability of the best link at each node. Node $u$ has nothing to fall back on and its value doubles to $5.71$, whereas $v$ keeps its second option and is worth $5.24$. The robust criterion protects against errors in the availability law. It is not a tail-risk criterion for a known law, which is a complementary question (\cref{sec:related}).

\begin{figure}[t]
\centering
\begin{tikzpicture}[>=Stealth, node distance=1.6cm, every node/.style={font=\small},
  st/.style={circle,draw,minimum size=6.5mm,inner sep=0pt}]
\node[st] (o) {$o$};
\node[st, above right=0.55cm and 1.7cm of o] (u) {$u$};
\node[st, below right=0.55cm and 1.7cm of o] (v) {$v$};
\node[st, right=3.4cm of o] (d) {$d$};
\node[st, below right=0.9cm and 0.8cm of v] (w) {$w$};
\draw[->] (o) -- node[above left=-1pt]{2} (u);
\draw[->] (o) -- node[below left=-1pt]{2} (v);
\draw[->] (u) -- node[above right=-1pt]{2} (d);
\draw[->] (v) -- node[above=-1pt, pos=0.4]{2.2} (d);
\draw[->] (v) -- node[below left=-2pt]{1} (w);
\draw[->] (w) -- node[below right=-2pt]{2} (d);
\end{tikzpicture}

\vspace{2mm}
\begin{tabular}{lccccc}
\toprule
Criterion & $V(u)$ & $V(v)$ & via $u$ & via $v$ & choice \\
\midrule
Nominal (all links available) & 2.00 & 2.20 & 4.00 & 4.20 & $u$\\
Risk-neutral SAS, $\rho=0.7$ & 2.86 & 2.78 & 4.86 & 4.78 & $v$\\
Robust SAS, $\Gamma=1$, $\lo=0.35$ & 5.71 & 5.24 & 7.71 & 7.24 & $v$\\
\bottomrule
\end{tabular}
\caption{Motivating example. Link costs are on the arcs. Each link is available independently with probability $0.7$ at each visit, and waiting costs $2$ and redraws availability. $V(u)$ and $V(v)$ are the costs-to-go from the intermediate nodes, and ``via $u$'' and ``via $v$'' add the first link. All values are computed exactly by value iteration. Node $v$ is worth more than its nominal distance suggests because it offers two ways forward. Node $u$ is worth less because its single exit may be closed. The robust criterion amplifies the difference, since only $v$ can absorb a degraded link.}
\label{fig:motivation}
\end{figure}

\paragraph{Position with respect to the state of the art}
Three lines of work meet in this problem, and none covers it fully (\cref{sec:related}). Work on stochastic and varying action sets \citep{boutilier2018sas,chandak2020sas,chandak2020lifelong,jain2022know} models random availability, but assumes a known or sampled law and optimises the expected return. Robust MDPs and robust RL \citep{iyengar2005robust,nilim2005robust,wiesemann2013robust,wang2021online,panaganti2022sample,shi2024offline} protect against misspecified \emph{transition} models, and action-robust RL \citep{tessler2019action} against perturbed \emph{executions} of the chosen action. Neither lets the adversary act on which options exist before the agent chooses, which is what failures do. Routing under uncertainty, from the Canadian Traveller Problem \citep{papadimitriou1991shortest,barnoy1991ctp,eyerich2010ctp} to reliable and robust routing \citep{fan2006sota,samaranayake2012sota,manseur2017algorithm,manseur2020robust}, studies blocked links and random travel times with problem-specific algorithms. Our model keeps the observed random action sets of SAS-MDPs and adds an adversary over their law in the style of robust MDPs, for any finite SAS-MDP.

\newpage
\paragraph{Contributions}
\begin{enumerate}[leftmargin=*,itemsep=2pt]
\item \textbf{A robust SAS-MDP model} (\cref{sec:model}). An adversary may degrade the availability of a limited number of options at each decision. The model contains the risk-neutral SAS-MDP and $N$-$k$-style removal as extreme cases.
\item \textbf{Planning theory} (\cref{sec:theory}). Robust values are computed exactly by dynamic programming, and optimal policies remain rankings of the actions. Additional or more reliable options always have value. The robust value certifies the cost of the robust policy, also when availabilities are estimated from data.
\item \textbf{Learning algorithms} (\cref{sec:learning}). Expected and Robust SAS Q-learning estimate availability from the observed action sets and compute their learning targets exactly. They converge with and without discounting, and they come with a finite-sample bound.
\item \textbf{A global budget} (\cref{sec:global}). A less conservative variant limits the total number of degradations over an episode. It is solved exactly when the agent observes the degradations and certified otherwise.
\item \textbf{Experiments} (\cref{sec:experiments}). On the Sioux Falls road network, robust policies reduce the tail of travel and evacuation times under disruptions at a small nominal premium. The certificates are valid and become tight as data accumulate. The code will be made publicly available after acceptance.
\end{enumerate}

\paragraph{Organisation of the paper}
\Cref{sec:related} reviews related work. \Cref{sec:model} defines the robust SAS-MDP and its Bellman operator, and \cref{tab:notation} lists the notation. \Cref{sec:theory} establishes the properties of the model, including data-driven certificates. \Cref{sec:learning} develops the learning algorithms and their guarantees, and \cref{sec:global} extends the model to a global budget. \Cref{sec:experiments} reports the experiments, and \cref{sec:discussion} discusses the results, their limitations and perspectives. The appendices contain the proofs and additional results.

\section{Related work}
\label{sec:related}

Our model draws on four bodies of work: methods for stochastic or varying action sets, robust and risk-sensitive reinforcement learning, routing under uncertainty, and the use of RL in the applications we study. \Cref{tab:positioning} summarises the comparison.

\begin{table}[t]
\centering
\caption{Positioning. ``Random action sets'': the available actions are random and observed before choosing. ``Robust to the law'': guarantees under an uncertain availability or transition law. ``Learning'': model-free algorithm with convergence guarantee. ``Graph routing'': applies to routing on general networks.}
\label{tab:positioning}
\small
\resizebox{\linewidth}{!}{%
\begin{tabular}{lcccc}
\toprule
Work & Random action sets & Robust to the law & Learning & Graph routing \\
\midrule
SAS-MDPs \citep{boutilier2018sas,chandak2020sas} & yes & no & yes & no \\
Robust MDPs / robust RL \citep{iyengar2005robust,wang2021online,panaganti2022sample} & no & yes (transitions) & yes & no \\
Action-robust RL \citep{tessler2019action} & no (action replaced) & yes & yes & no \\
Adversarial action removal \citep{kujur2026disappear} & masked, adversarial & attack, no guarantee & yes & no \\
CTP and $k$-CTP \citep{papadimitriou1991shortest,barnoy1991ctp,eyerich2010ctp} & blocked edges & $k$-CTP only & no & yes \\
Reliable routing (SOTA) \citep{fan2006sota,samaranayake2012sota} & no (random times) & no & no & yes \\
\textbf{This paper} & yes & yes (availability) & yes & yes \\
\bottomrule
\end{tabular}}
\end{table}

The decision model we build on was introduced by \citet{boutilier2018sas}, who defined SAS-MDPs, proved that Q-learning with sampled action sets converges, and gave value iteration under the product distribution assumption (PDA), where each action is available independently. \citet{chandak2020sas} derived policy gradients for the same model, and \citet{chandak2020lifelong} considered action sets that grow over time. When action sets vary across episodes or tasks, learning has been addressed through action representations that generalise to unseen actions \citep{jain2020generalization,jain2022know}. Action masking, which removes invalid actions from the support of the policy, is standard in discrete policy gradients \citep{huang2022masking} and was recently extended to continuous action spaces \citep{stolz2024masking}. In bandits, the analogous setting is that of sleeping experts and bandits with stochastic availability \citep{kanade2009sleeping,kleinberg2010sleeping}. All these works treat availability as a known or sampled process and optimise the expected return. Our Expected SAS-Q algorithm is the expected-target counterpart of the sampled SAS Q-learning of \citet{boutilier2018sas}, in the same way that Expected SARSA relates to SARSA \citep{vanseijen2009expected}, and Robust SAS-Q goes beyond this line.

Robust MDPs optimise against the worst transition model in an uncertainty set, and rectangularity, which lets the adversary choose independently at each state, makes dynamic programming exact \citep{iyengar2005robust,nilim2005robust,wiesemann2013robust}. Recent work developed model-free robust Q-learning \citep{wang2021online}, sample-complexity bounds with a generative model \citep{panaganti2022sample,shi2023curious} and from offline data \citep{shi2024offline}, and robust policy gradients \citep{kumar2023rpg}, reviewed by \citet{moos2022review}. These works place the uncertainty on transitions. Action-robust RL \citep{tessler2019action} lets an adversary perturb the \emph{executed} action, whereas in our model the adversary acts on \emph{which options exist}, before the agent chooses. The nearest work in spirit is the study of \citet{kujur2026disappear}, in which a learned adversary masks actions in self-play games under a budget, but it evaluates attacks on trained agents rather than a Bellman operator with guarantees. Our ambiguity set follows the integer-budget uncertainty of \citet{bertsimas2004price}, and its undiscounted version is a stochastic shortest path game \citep{patek1999sspgames,bertsekas1991ssp}. Risk-sensitive criteria such as CVaR \citep{rockafellar2000cvar,chow2015cvar} protect against bad outcomes under a \emph{known} law. They are complementary to ours, and we use CVaR as an evaluation metric.

Routing is where unavailable actions have been studied longest, under the name of blocked edges. The Canadian Traveller Problem (CTP) asks for a route when blocked edges are discovered on arrival and remain blocked \citep{papadimitriou1991shortest,barnoy1991ctp}, and its $k$-CTP variant allows at most $k$ blockages \citep{barnoy1991ctp,eyerich2010ctp,bellitto2024temporal}. Closest to the per-visit availability of SAS-MDPs are stochastic shortest paths with recourse \citep{polychronopoulos1996recourse} and the CTP variant with costs resampled at each visit \citep{nikolova2008ctp}. Another line keeps all links available but makes travel times random, and maximises the probability of arriving on time \citep{fan2006sota,nie2006sota,samaranayake2012sota}, and robust routing strategies were studied in the same spirit \citep{farhi2015robust,manseur2017robust,manseur2017algorithm,manseur2020robust}. Learning-based routing dates back to Q-routing \citep{boyan1994qrouting}, and recent work uses distributional RL for risk-aware route planning \citep{lin2023distributional} and reliable RL for on-time arrival \citep{farhi2025r2l}. Our model differs from the CTP in that availability is redrawn at every visit, which yields exact dynamic programming, and from reliable routing in that the uncertainty bears on the action set rather than on travel times.

The same questions arise in evacuation. Evacuation routing has been formulated as capacity-constrained network routing \citep{lu2005evacuation} and addressed with graph neural networks and deep RL \citep{lischka2026greateer}, with blocked roads usually handled by re-solving. Evacuation fits our model directly, with each road or exit usable only with some probability that is uncertain during the event.

\section{Model}
\label{sec:model}

This section defines the model in general form, for an arbitrary finite decision problem whose actions may be unavailable. It proceeds in five steps. \Cref{sec:model-sas} recalls the SAS-MDP and adds two fallback actions that are always available. \Cref{sec:model-ambiguity} introduces the budgeted ambiguity set, which is the main modelling contribution. \Cref{sec:model-cost} defines the robust cost of a policy. \Cref{sec:model-operator} writes the corresponding robust Bellman operator. \Cref{sec:model-eval} shows how to evaluate this operator exactly. Each step is illustrated with route guidance and evacuation. \Cref{tab:notation} collects the notation used in the whole paper.

{\footnotesize
\renewcommand{\arraystretch}{1.0}
\setlength{\LTpre}{4pt}\setlength{\LTpost}{4pt}
\begin{longtable}{p{0.18\textwidth}p{0.42\textwidth}p{0.29\textwidth}}
\caption{Notation. The last column gives the meaning of each symbol in the route guidance application.}\label{tab:notation}\\
\toprule
Symbol & Meaning (general model) & Route guidance example \\
\endfirsthead
\multicolumn{3}{l}{\emph{\cref{tab:notation} continued}}\\
\toprule
Symbol & Meaning (general model) & Route guidance example \\
\midrule
\endhead
\bottomrule
\endlastfoot
\midrule
\multicolumn{3}{l}{\emph{Decision model}}\\
$\N$, $\D\subset\N$ & finite set of states, set of terminal states & intersections, destination \\
$E(s)$ & uncertain actions at $s$, each of which may be unavailable & roads leaving intersection $s$ \\
$m$ & number of uncertain actions at a state, $m=|E(s)|$ & out-degree of the intersection \\
$\wait$, $\bail$ & fallback actions \emph{wait} and \emph{bail}, always available & hold at the intersection, abandon the trip \\
$c(s,a)$, $\cw$, $G$ & cost of action $a$, cost of waiting, cost of bailing & travel time, waiting time, cost of abandoning \\
$c_{\min}$, $c_{\max}$ & smallest cost of an action (waiting included), largest cost of an uncertain action & \\
$P(s'\mid s,a)$ & probability of moving to $s'$ after action $a$ at $s$ & equals $1$ for the downstream intersection \\
$h(a)$ & next state of $a$ when transitions are deterministic & downstream intersection of road $a$ \\
$\gamma\in(0,1]$ & discount factor ($\gamma=1$: total cost) & $\gamma=1$ (expected travel time) \\
$\pi$ & policy of the agent & guidance strategy \\
\midrule
\multicolumn{3}{l}{\emph{Availability and ambiguity}}\\
$\avail_t\subseteq E(s_t)$ & random set of available actions at decision $t$ & roads found open on arrival \\
$\alpha$ & a particular subset of $E(s)$ (a possible value of $\avail_t$) & a particular pattern of open roads \\
$\rho_a$ & nominal availability: probability that $a$ is available & estimated probability that road $a$ is open \\
$\lo_a\le\rho_a$ & pessimistic availability of $a$ & in experiments $\lo_a=0.5\rho_a$ \\
$\varrho=(\varrho_a)_{a\in E(s)}$ & generic availability vector, one probability per action & any assumed set of opening probabilities \\
$\Pb_\varrho(\cdot\mid s)$ & law of $\avail_t$ defined by $\varrho$ through \eqref{eq:pda} & probabilities of the patterns of open roads \\
$\Gamma$ & budget: number of actions per decision whose availability may be degraded & number of roads per intersection that may be worse than estimated \\
$S$, $\rho^S$ & set of degraded actions, availability vector after degradation \eqref{eq:degraded} & roads assumed less reliable \\
$\U_\Gamma(s)$ & ambiguity set: laws obtained by degrading at most $\Gamma$ actions \eqref{eq:ambiguity} & all scenarios of misestimation within the budget \\
$\sigma$ & adversary strategy: rule choosing $S$ at every decision & the pattern of misestimation \\
\midrule
\multicolumn{3}{l}{\emph{Values and operators}}\\
$J^\pi_\Gamma(s)$ & robust cost of $\pi$ from $s$ \eqref{eq:robust-cost} & guaranteed expected travel time of $\pi$ \\
$V^*_\Gamma(s)$ & robust optimal value, $\inf_\pi J^\pi_\Gamma(s)$ & best guaranteed expected travel time \\
$V^*_0(s)$ & risk-neutral SAS value (case $\Gamma=0$) & best expected travel time with closures \\
$\Vnom(s)$ & nominal value: optimal cost if every action is always available & shortest-path travel time \\
$q_V(s,a)$, $f_V(s)$ & value of taking $a$, value of the best fallback \eqref{eq:qf} & time via road $a$, time if waiting or abandoning \\
$T_\Gamma$ & robust Bellman operator \eqref{eq:robust-operator} & \\
$x\wedge y$ & minimum of $x$ and $y$, $\min\{x,y\}$, applied state by state & \\
$\|\cdot\|$, $\mathcal B$ & sup norm, set of value functions with values in $[0,G]$ & \\
$K^*$, $r(s)$ & reachability core and rank of $s$ (\cref{prop:core}) & intersections that survive any $\Gamma$ closures \\
\midrule
\multicolumn{3}{l}{\emph{Data and global budget}}\\
$\rho^0_a$ & historical availability of $a$ (unknown), which generated the data & opening probability in the records \\
$M$ & total number of uncertain actions, $\sum_{s\notin\D}|E(s)|$ & number of directed roads \\
$1-\delta$ & confidence level of a data-driven certificate & e.g.\ $95\%$ \\
$\varepsilon(n)$, $\bar\rho_a$ & confidence radius, lower confidence bound \eqref{eq:lcb} & cautious opening probability \\
$\bar V^*_\Gamma$, $\bar\pi_\Gamma$ & value and policy of the data-driven robust model & certified travel time and its ranking \\
$B$, $b$ & global budget, remaining budget (\cref{sec:global}) & degraded roads allowed per trip \\
$J^\pi_{\Gamma,B}$, $V^*_{\Gamma,B}$ & robust cost under the global budget, optimal value when the budget is observed & \\
\midrule
\multicolumn{3}{l}{\emph{Learning}}\\
$Q(s,a)$ & Q-function: value of taking $a$ at $s$ then acting optimally & learned travel time via road $a$ \\
$\Psi_\Gamma$ & value of the next state used in the learning target \eqref{eq:psi} & \\
$n_a$, $u_a$ & number of observations of $a$, number of times $a$ was available & vehicles reaching road $a$, how many found it open \\
$\hat\rho_a$, $\kappa$ & estimated availability \eqref{eq:laplace}, trust factor ($\hat{\lo}=\kappa\hat\rho$) & estimated opening probability \\
$y_t$, $\eta$ & learning target, step size & \\
$\mathcal X$, $N$ & state-action pairs of the Q-table, their number & \\
$K$ & number of synchronous iterations (\cref{thm:rate}) & \\
\end{longtable}
}

\subsection{Decision problems with stochastic action sets}
\label{sec:model-sas}

We consider a decision maker, the \emph{agent}, who must bring a system from an initial state to one of several terminal states at minimum expected cost, while some actions may be unavailable when a decision is made.

\paragraph{States and actions}
Let $\N$ be a finite set of states and $\D\subset\N$ a set of terminal (absorbing) states. At every non-terminal state $s$, the set $E(s)$ contains the \emph{uncertain actions}, which may or may not be available. Action $a\in E(s)$ has a cost $c(s,a)>0$ and moves the system to state $s'$ with probability $P(s'\mid s,a)$. When the transition is deterministic, we write $h(a)$ for the next state. Two \emph{fallback actions} are always available. \emph{Wait} ($\wait$) costs $\cw>0$ and keeps the system in $s$, after which the availability of the uncertain actions is drawn again. \emph{Bail} ($\bail$) costs $G>0$ and ends the episode. These fallbacks make the model well defined when no uncertain action is available, a case left implicit in \citet{boutilier2018sas}, and the bail cost caps every value.

\paragraph{Random availability}
At each decision epoch $t$, in state $s_t$, only a random subset $\avail_t\subseteq E(s_t)$ of the uncertain actions is available. Under the product distribution assumption (PDA) of \citet{boutilier2018sas}, each action $a$ is available with probability $\rho_a\in[0,1]$, independently of the other actions and of the past. The probability that the available set is exactly a given subset $\alpha\subseteq E(s)$ is then
\begin{equation}
\Pb_\rho(\avail_t=\alpha\mid s_t=s)=\prod_{a\in\alpha}\rho_a\prod_{a\in E(s)\setminus\alpha}(1-\rho_a).
\label{eq:pda}
\end{equation}
For any vector $\varrho=(\varrho_a)_{a\in E(s)}$ of probabilities, we write $\Pb_\varrho(\cdot\mid s)$ for the law given by \eqref{eq:pda} with $\varrho$ in place of $\rho$.

\paragraph{Decisions and objective}
The agent observes $\avail_t$ and then chooses $a_t\in\avail_t\cup\{\wait,\bail\}$. It pays the cost of that action and the system moves to the next state. A policy $\pi$ selects $a_t$ from the history and the current available set. The objective is to minimise the expected sum of costs, discounted by a factor $\gamma\in(0,1]$. With $\gamma=1$, which we use in the experiments, this is the expected total cost.

\paragraph{Examples}
In route guidance, a state is an intersection, an uncertain action is an outgoing road, and $\rho_a$ is the probability that the road is open when the traveller reaches it. Waiting means holding at the intersection, and bailing means abandoning the trip. Evacuation is similar, with origins in a hazard zone, destinations at shelters, and bailing as a rescue by an emergency service.

\subsection{Budgeted availability ambiguity}
\label{sec:model-ambiguity}

The probabilities $\rho_a$ are estimates, and they tend to be optimistic precisely when conditions are worst. We therefore allow the true availability probabilities to be lower than $\rho$ for a limited number of actions. Two parameters formalise this idea, a \emph{pessimistic availability} $\lo_a\in[0,\rho_a]$ for each action, which says how bad its availability can be, and a \emph{budget} $\Gamma\in\{0,1,2,\dots\}$, which says how many actions may be degraded at each decision.

\paragraph{Degraded availability vectors}
Let $S\subseteq E(s)$ be a set of actions whose availability is degraded. The availability vector after degradation, $\rho^S$, is obtained from $\rho$ by replacing the availability of each action of $S$ by its pessimistic value:
\begin{equation}
\rho^S_a=
\begin{cases}
\lo_a & \text{if } a\in S \quad\text{(degraded action)},\\[2pt]
\rho_a & \text{if } a\in E(s)\setminus S \quad\text{(action with nominal availability)}.
\end{cases}
\label{eq:degraded}
\end{equation}

\begin{definition}[Budgeted ambiguity set]
The ambiguity set at state $s$ is the set of laws of the available set that are obtained by degrading at most $\Gamma$ actions of $E(s)$:
\begin{equation}
\U_\Gamma(s)=\Bigl\{\ \Pb_{\rho^S}(\cdot\mid s)\ :\ S\subseteq E(s)\ \text{ and }\ |S|\le\Gamma\ \Bigr\}.
\label{eq:ambiguity}
\end{equation}
\end{definition}

\paragraph{Laws in the ambiguity set}
A \emph{law} here is a probability distribution of the random available set $\avail_t$. It gives, for every subset $\alpha\subseteq E(s)$, the probability that exactly the actions of $\alpha$ are available, as in \eqref{eq:pda}. Choosing a law in $\U_\Gamma(s)$ amounts to choosing a set $S$ of at most $\Gamma$ actions and lowering their availability from $\rho_a$ to $\lo_a$. With $m=|E(s)|$ actions, $\U_\Gamma(s)$ contains $\sum_{b=0}^{\Gamma}\binom{m}{b}$ laws. For example, consider node $v$ in \cref{fig:motivation}, with two actions $a_1$ and $a_2$, $\rho=(0.7,0.7)$, $\lo=(0.35,0.35)$ and $\Gamma=1$. The ambiguity set contains the three laws below.
\begin{center}
\small
\begin{tabular}{lcccc}
\toprule
Degraded set $S$ & $\Pb(\{a_1,a_2\})$ & $\Pb(\{a_1\})$ & $\Pb(\{a_2\})$ & $\Pb(\emptyset)$ \\
\midrule
$\emptyset$ (nominal law) & 0.490 & 0.210 & 0.210 & 0.090 \\
$\{a_1\}$ & 0.245 & 0.105 & 0.455 & 0.195 \\
$\{a_2\}$ & 0.245 & 0.455 & 0.105 & 0.195 \\
\bottomrule
\end{tabular}
\end{center}
Degrading $a_1$ makes every pattern in which $a_1$ is available less likely, and more than doubles the probability that neither action is available.

\paragraph{Interpretation of the parameters}
$\Gamma$ counts how many options per decision may be worse than estimated, and $\lo$ says how much worse. With $\Gamma=1$ and $\lo=0.5\rho$, as in our experiments, a route guidance system is protected if, at every intersection, at most one outgoing road is less reliable than the historical data suggest, with a probability of being open down to half the estimated one. The case $\Gamma=0$ trusts the estimates fully, and a large $\Gamma$ distrusts all of them.

\subsection{The robust cost of a policy}
\label{sec:model-cost}

To evaluate a policy against the ambiguity set, we let an adversary choose, at every decision, the plausible law that is worst for the agent. At every epoch $t$, the \emph{adversary} first chooses a set $S_t\subseteq E(s_t)$ with $|S_t|\le\Gamma$, that is, a law $\Pb_{\rho^{S_t}}$ in $\U_\Gamma(s_t)$, possibly depending on the whole history. \emph{Nature} then draws $\avail_t$ from this law, and the \emph{agent} observes $\avail_t$, chooses $a_t$, pays its cost $c_t$, and the system moves to $s_{t+1}$. An \emph{adversary strategy} $\sigma$ is a rule that selects $S_t$ at every epoch. For a policy $\pi$, an adversary strategy $\sigma$ and an initial state $s$, let $J^{\pi,\sigma}(s)=\E^{\pi,\sigma}_s\bigl[\sum_{t\ge0}\gamma^t c_t\bigr]$ be the expected cost. The \emph{robust cost} of $\pi$ and the robust optimal value are
\begin{equation}
J^\pi_\Gamma(s)=\sup_\sigma\ J^{\pi,\sigma}(s),
\qquad
V^*_\Gamma(s)=\inf_\pi J^\pi_\Gamma(s)=\inf_\pi\sup_\sigma J^{\pi,\sigma}(s).
\label{eq:robust-cost}
\end{equation}
The expectation is taken over the available sets and the transitions, and only the choice of the law is worst case, so $J^\pi_\Gamma(s)$ is a guaranteed expected cost.

\paragraph{Rectangularity}
The budget applies separately to each decision. What the adversary does at one decision does not restrict what it can do at another. In the robust MDP literature, this property is called \emph{rectangularity}, because the set of joint choices over all states is a Cartesian product (a ``rectangle'') of the per-state sets $\U_\Gamma(s)$. Rectangularity allows the worst case to be computed state by state, by dynamic programming \citep{iyengar2005robust,nilim2005robust}. It also makes the model conservative. A traveller who crosses ten intersections is protected against one degraded road at each of them, even if in reality only one or two roads are affected. \Cref{sec:global} relaxes this assumption with a global budget.

\subsection{The robust Bellman operator}
\label{sec:model-operator}

Dynamic programming computes $V^*_\Gamma$ as the fixed point of a Bellman operator. The operator acts on arbitrary \emph{value functions}. A value function $V:\N\to\R$ is any assignment of a cost-to-go $V(s)$ to every state, with $V(d)=0$ on $\D$. It is a candidate for, but not necessarily equal to, the optimal value $V^*_\Gamma$ of \eqref{eq:robust-cost}, which is the particular value function that the operator will characterise. Given such a $V$, define the value of taking an uncertain action $a$ at $s$ and the value of the best fallback action:
\begin{equation}
q_V(s,a)=c(s,a)+\gamma\sum_{s'\in\N}P(s'\mid s,a)\,V(s'),\qquad
f_V(s)=\min\bigl\{\cw+\gamma V(s),\ G\bigr\}.
\label{eq:qf}
\end{equation}
The robust Bellman operator $T_\Gamma$ is defined by $(T_\Gamma V)(d)=0$ for $d\in\D$ and, for $s\notin\D$,
\begin{equation}
(T_\Gamma V)(s)=\max_{\substack{S\subseteq E(s)\\|S|\le\Gamma}}\ \E_{\avail\sim\Pb_{\rho^S}(\cdot\mid s)}\Bigl[\ \min\Bigl\{\min_{a\in\avail}q_V(s,a),\ f_V(s)\Bigr\}\Bigr].
\label{eq:robust-operator}
\end{equation}
Read from the inside out, the operator follows the sequence of moves. The agent takes the best available action or a fallback, nature averages over the available sets, and the adversary chooses the degradations that make this average largest. In \cref{fig:motivation}, the adversary at $v$ degrades the direct link to $d$, which is the one the agent relies on most.

\paragraph{Order of the optimisations}
In \eqref{eq:robust-cost} the infimum over policies is outside the supremum over adversaries, whereas in \eqref{eq:robust-operator} the maximum over degradations is outside the minimum over actions. The two orders are consistent, and \eqref{eq:robust-operator} is the Bellman equation of \eqref{eq:robust-cost}. The infimum in \eqref{eq:robust-cost} is over \emph{policies}, which are rules that map the observed available set (and the history) to an action, and the adversary chooses its strategy knowing the rule. The minimum in \eqref{eq:robust-operator} is over \emph{actions}, taken after the available set is observed, which is after the adversary has chosen $S$. Within one decision, choosing the rule first and then letting the adversary choose $S$ gives the value $\min_{\text{rule}}\max_S\E_{\avail}[\,q_V(s,\text{rule}(\avail))\,]$. The rule that takes the best available action minimises the integrand for every realised set, and hence for every $S$ at once, so this value equals $\max_S\E_{\avail}[\min_{a\in\avail}q_V(s,a)]$, the value of \eqref{eq:robust-operator} (with the fallbacks included in the minimum). The agent does not need to know $S$ to respond optimally. Over the whole horizon, \cref{thm:wellposed}(iv) shows that the infimum and the supremum in \eqref{eq:robust-cost} can be exchanged, so that the game has a value and the order of the players does not matter.

\paragraph{Special cases}
With $\Gamma=0$, no action is degraded and $T_0$ is the risk-neutral SAS Bellman operator of \citet{boutilier2018sas}, with explicit wait and bail actions. With $\rho\equiv1$ and $\lo\equiv0$, the adversary simply removes $\Gamma$ actions and the agent takes the $(\Gamma+1)$-th best one. We call this \emph{pure $\Gamma$-removal}. It is the analogue of the $N$-$k$ contingency criterion of network reliability and of the $k$-Canadian Traveller Problem in routing, applied at every decision. Intermediate values of $\lo$ express partial trust in the estimates, which is the regime we recommend (\cref{cor:grid}).

\subsection{Evaluating the operator: the decision-list formula}
\label{sec:model-eval}

The expectation in \eqref{eq:robust-operator} is a sum over all subsets of $E(s)$, but under PDA it has a closed form \citep{boutilier2018sas}. Fix a state $s$, a value function $V$, and a \emph{generic availability vector} $\varrho=(\varrho_a)_{a\in E(s)}$. In the operator, $\varrho$ is the degraded vector $\rho^S$ of each candidate set $S$, and $\varrho=\rho$ when $\Gamma=0$. Sort the uncertain actions by increasing value, $q_{(1)}\le q_{(2)}\le\dots$, keep only the \emph{useful} ones, with $q_{(i)}<f_V(s)$, and write $\varrho_{(i)}$ for the availability of the $i$-th best useful action. Then
\begin{equation}
\E_{\avail\sim\Pb_\varrho}\Bigl[\min\Bigl\{\min_{a\in\avail}q_V(s,a),\,f_V(s)\Bigr\}\Bigr]
=\sum_{i}\varrho_{(i)}\prod_{j<i}\bigl(1-\varrho_{(j)}\bigr)\,q_{(i)}
+\prod_{i}\bigl(1-\varrho_{(i)}\bigr)\,f_V(s).
\label{eq:decision-list}
\end{equation}
The agent takes the $i$-th best action exactly when it is available and all better actions are not, and the factor in front of $q_{(i)}$ is the probability of this event. The last term is the probability that no useful action is available. In \cref{fig:motivation}, at node $v$ under the nominal law, this gives
\[
V(v)=0.7\cdot2.2+0.21\cdot3.86+0.09\cdot\bigl(2+V(v)\bigr),
\]
hence $V(v)=2.78$. Formula \eqref{eq:decision-list} costs $O(m\log m)$ operations, and the robust operator evaluates it for every set of at most $\Gamma$ useful actions, which costs $O\bigl(\sum_{b\le\Gamma}\binom{m}{b}\,m\bigr)$ operations per state, a polynomial in $m$ for fixed $\Gamma$. On Sioux Falls, robust value iteration converges in well under a second.

\section{Theory}
\label{sec:theory}

This section establishes the properties of the model of \cref{sec:model}, in general form. We show that robust values and policies are computed exactly (\cref{thm:wellposed}), explain when pure removal is informative (\cref{prop:core,cor:grid}), show how values depend on the number and reliability of the options (\cref{thm:monotone}), and derive guarantees, first with known and then with estimated availabilities (\cref{prop:certificate,thm:datadriven,prop:pricedata}). Each result is followed by its interpretation in the applications. All proofs are in \ref{app:proofs}.

\paragraph{Background notions}
A \emph{value function} $V$ assigns a cost-to-go to every state. The \emph{sup norm} $\|V-V'\|=\max_s|V(s)-V'(s)|$ measures the largest difference between two value functions. We write $\mathcal{B}=\{V:\N\to[0,G],\ V|_\D=0\}$ for the value functions with values between $0$ and the bail cost. An operator $T$ is \emph{monotone} if $V\le V'$ (state by state) implies $TV\le TV'$. It is a \emph{$\gamma$-contraction} if $\|TV-TV'\|\le\gamma\|V-V'\|$ for all $V,V'$, that is, if each application of $T$ brings any two value functions closer by the factor $\gamma<1$. By Banach's fixed-point theorem, a contraction has a unique \emph{fixed point} $V=TV$, and the iteration $V_{k+1}=TV_k$ (value iteration) converges to it from any starting point. Finally, a \emph{decision list} at state $s$ is a ranking of the actions of $E(s)$. The agent that follows it takes the first available action in the ranking, or a fallback action if all useful actions are unavailable.

\subsection{Computing robust values and policies}

\begin{theorem}[Well-posedness]
\label{thm:wellposed}
\begin{enumerate}[label=(\roman*),leftmargin=*,itemsep=1pt]
\item $T_\Gamma$ is monotone and maps $\mathcal{B}$ into itself.
\item If $\gamma<1$, $T_\Gamma$ is a $\gamma$-contraction. Its unique fixed point is the robust optimal value $V^*_\Gamma$ of \eqref{eq:robust-cost}. The policy that, given the available set $\avail_t$, chooses
\[
a_t\in\arg\min\Bigl\{\min_{a\in\avail_t}q_{V^*_\Gamma}(s_t,a),\ f_{V^*_\Gamma}(s_t)\Bigr\}
\]
is a decision list, and it is optimal against every adversary strategy, including strategies that depend on the whole history.
\item If $\gamma=1$, $T_\Gamma$ has a unique fixed point among all functions $V:\N\to\R$ with $V|_\D=0$. This fixed point is $V^*_\Gamma$, it lies in $\mathcal B$, value iteration converges to it from any starting point, and the same decision-list policy is optimal.
\item For every $\gamma\in(0,1]$, the game has a value, $V^*_\Gamma(s)=\inf_\pi\sup_\sigma J^{\pi,\sigma}(s)=\sup_\sigma\inf_\pi J^{\pi,\sigma}(s)$. Let $\sigma^*$ be the stationary adversary that, at every visit to $s$, degrades a set $S$ that attains the maximum in \eqref{eq:robust-operator} for $V=V^*_\Gamma$. Then $J^{\pi,\sigma^*}\ge V^*_\Gamma$ for every policy $\pi$, and $(\pi_\Gamma,\sigma^*)$ is a saddle point.
\end{enumerate}
\end{theorem}

The robust values are computed by repeating the update \eqref{eq:robust-operator} until it no longer changes, and robustness does not make the policy more complex. The optimal robust policy is a ranking of the actions at each state, computed once and executed by taking the first available action, and even an adaptive adversary cannot do better against it than $V^*_\Gamma$. Conversely, a simple adversary that degrades, at each state, the same worst-case set forces every policy, even one that knows the degradations, to pay at least $V^*_\Gamma$.

\emph{In the applications.} A route guidance system precomputes, for every intersection, a ranking of the outgoing roads, and the traveller takes the first open road, exactly as with a nominal routing table. Without discounting, uniqueness comes from two features of the model: bailing ends the episode whatever the adversary does, and every action costs at least $c_{\min}=\min\{\min_{s,a}c(s,a),\cw\}>0$, so a policy that never terminates pays an infinite cost \citep{patek1999sspgames}.

\subsection{When is pure removal informative?}

The next result concerns the extreme case of pure $\Gamma$-removal ($\rho\equiv1$, $\lo\equiv0$). It assumes deterministic transitions, so that each action $a$ leads to a known state $h(a)$, as in network problems. Define a nested sequence of sets of states, starting from the terminal states and adding, at each step, the states that have at least $\Gamma+1$ actions leading into the current set:
\[
K_0=\D,\qquad K_{j+1}=K_j\cup\Bigl\{s\in\N:\ \bigl|\{a\in E(s):\ h(a)\in K_j\}\bigr|\ge\Gamma+1\Bigr\}.
\]
The \emph{reachability core} is the union $K^*=\bigcup_jK_j$, and the \emph{rank} of a state of the core is $r(s)=\min\{j:\ s\in K_j\}$. Let $c_{\max}$ be the largest action cost.

\begin{proposition}[Pure removal and the reachability core]
\label{prop:core}
Let $\rho\equiv1$, $\lo\equiv0$, $\gamma=1$, and assume deterministic transitions. Then:
\begin{enumerate}[label=(\roman*),leftmargin=*,itemsep=1pt]
\item every state of the core satisfies $V^*_\Gamma(s)\le\min\{c_{\max}\,r(s),\ G\}$
\item every state outside the core satisfies $V^*_\Gamma(s)=G$.
\end{enumerate}
\end{proposition}

The core is the set of states from which the agent can force its way to a terminal state although $\Gamma$ of its actions are removed at every step. Outside the core, an adversary that always removes the few actions leading into it traps the agent, so pure removal values every such state at the bail cost $G$, whatever its distance. Pure removal is informative only when the problem offers many parallel ways to the terminal states.

\begin{corollary}
\label{cor:grid}
In an $n\times n$ grid with a single destination at a corner, every node has at most one link into $\D$. Hence $K^*=\D$ and, for every $\Gamma\ge1$, $V^*_\Gamma=G$ at every node except the destination. Pure removal cannot distinguish any two origins.
\end{corollary}

\emph{In the applications.} The same collapse happens in \cref{fig:motivation}, where no node has two links into $d$. It also happens on the Sioux Falls network used in our experiments (\cref{sec:exp-setup,sec:exp-apps}), where no node has two links into destination node 10, so that pure single-road removal declares every origin stranded.
This is why we do not use pure removal in the experiments, where it collapses to ``always abandon''. Partial degradation ($\lo>0$) keeps the robust value informative while keeping the spirit of $N$-$k$ analysis.

\subsection{The value of options and of reliability}

The next result compares three value functions. The \emph{nominal value} $\Vnom(s)$ is the optimal cost from $s$ when every action is always available, which on a network is the shortest-path distance. The \emph{risk-neutral SAS value} $V^*_0(s)$ is the robust value with $\Gamma=0$, as in \citet{boutilier2018sas}. The \emph{robust value} $V^*_\Gamma(s)$ is the optimal guaranteed expected cost when up to $\Gamma$ actions per decision may be degraded.
We write $x\wedge y=\min\{x,y\}$ for the minimum of two numbers, so that $(\Vnom\wedge G)(s)=\min\{\Vnom(s),G\}$ is the nominal value capped at the bail cost. Inequalities between value functions hold state by state.

\begin{theorem}[Monotonicity and the value of options]
\label{thm:monotone}
For every $\gamma\in(0,1]$:
\begin{enumerate}[label=(\roman*),leftmargin=*,itemsep=1pt]
\item the values are ordered as $\Vnom\wedge G\le V^*_0\le V^*_\Gamma\le V^*_{\Gamma+1}\le G$
\item $V^*_\Gamma$ is nonincreasing in each nominal availability $\rho_a$ and in each pessimistic availability $\lo_a$
\item adding an uncertain action to some $E(s)$, with any cost, transition and availabilities, does not increase $V^*_\Gamma$ at any state.
\end{enumerate}
\end{theorem}

Part (i) orders the criteria. Random availability can only increase the optimal cost compared with the case where everything is available, and a larger adversarial budget can only increase it further. Two gaps measure these increases. The \emph{availability premium} $V^*_0(s)-\Vnom(s)$ is the expected extra cost of waiting and detours caused by unavailable actions under the estimated law. The \emph{robustness premium} $V^*_\Gamma(s)-V^*_0(s)$ is the extra cost that must be budgeted to be protected against misestimated availabilities.
Parts (ii) and (iii) say that making actions more reliable, or adding an option, never hurts. An extra option helps exactly as much as it can replace options that may be unavailable.

\emph{Example.} In \cref{fig:motivation}, the single link at $u$ is closed with probability $0.3$, so the traveller waits on average $0.43$ times at cost $2$, and the availability premium at $u$ is $2.86-2=0.86$, the expected waiting cost. At $v$ the premium is only $2.78-2.2=0.58$, because when the direct link is closed the detour through $w$ is usually open. This difference reverses the ranking of the two routes, and the robustness premiums follow the same pattern ($2.85$ at $u$ against $2.46$ at $v$).

\emph{In the applications.} Part (ii) supports investment decisions, since hardening a road against flooding or clearing it faster after an incident lowers the robust cost at every state. Part (iii) is the formal version of the intuition that robust routes should go through states with many alternatives, and opening an emergency contraflow lane for an evacuation can only improve the guaranteed evacuation time.

\subsection{Guarantees and the price of robustness}

\begin{proposition}[Certificate and price of robustness]
\label{prop:certificate}
Let $\pi_\Gamma$ be the decision-list policy of \cref{thm:wellposed}.
\begin{enumerate}[label=(\roman*),leftmargin=*,itemsep=1pt]
\item Consider any availability process that, at each decision, draws $\avail_t$ from some law of $\U_\Gamma(s_t)$, chosen arbitrarily and possibly depending on the history. Under this process, the expected cost of $\pi_\Gamma$ from $s$ is at most $V^*_\Gamma(s)$.
\item In particular, under the nominal law, the expected cost $J_0^{\pi_\Gamma}(s)$ of the robust policy satisfies
\[
J_0^{\pi_\Gamma}(s)-V_0^*(s)\ \le\ V^*_\Gamma(s)-V^*_0(s).
\]
\end{enumerate}
\end{proposition}

Part (i) is a certificate. It bounds the expected cost of the robust policy under every availability process within the budget, including processes that adapt to the policy. Part (ii) bounds the \emph{price of robustness}, the extra expected cost paid in normal conditions, by the robustness premium, before any simulation.

\emph{In the applications.} An evacuation planner can publish $V^*_\Gamma$ as the guaranteed expected evacuation time of its plan. In \cref{fig:motivation}, the robust policy guarantees an expected travel time of at most $5.24$ from $v$ if, at every node, at most one link is half as likely to be open as estimated.

\subsection{Certificates from data}
\label{sec:theory-data}

\Cref{prop:certificate} assumes that the nominal availabilities $\rho$ are known. In practice they are estimated from a finite number of observations, and the certificate inherits the estimation error. This subsection shows how to keep a rigorous guarantee when $\rho$ is estimated. The idea is to separate two sources of error. The \emph{statistical error}, due to finite data, is handled with confidence bounds at a confidence level $1-\delta$. The \emph{shift}, due to conditions at deployment that are worse than when the data were collected, is handled with the budget $\Gamma$ and a degradation factor $\kappa$.

\paragraph{Data and shift model}
Let $\rho^0_a$ be the \emph{historical availability} of action $a$, the unknown probability with which $a$ was available while the data were collected. For each uncertain action $a$, the data contain $n_a$ observations of $a$, of which $u_a$ found $a$ available. Under PDA, these observations are independent Bernoulli variables with parameter $\rho^0_a$. This holds even when the data are collected along trajectories, because availability is redrawn independently at every visit, whatever led the agent there. Let $M=\sum_{s\notin\D}|E(s)|$ be the total number of uncertain actions.

\begin{assumption}[Bounded shift]
\label{ass:shift}
At every decision $t$ of the deployment, the actions of $E(s_t)$ are available independently with probabilities $\varrho_{t,a}$, possibly depending on the history, and there is a set $S_t\subseteq E(s_t)$ with $|S_t|\le\Gamma$ such that
\[
\varrho_{t,a}\ge\kappa\,\rho^0_a\quad\text{for } a\in S_t,
\qquad
\varrho_{t,a}\ge\rho^0_a\quad\text{for } a\in E(s_t)\setminus S_t.
\]
\end{assumption}

In route guidance, with $\Gamma=1$ and $\kappa=0.5$, this means that at every intersection at most one road is open less often than historically, and at least half as often.

\paragraph{Confidence bounds}
For $n\ge1$, define the confidence radius and the lower confidence bound
\begin{equation}
\varepsilon(n)=\sqrt{\frac{\ln\bigl(M\,n(n+1)/\delta\bigr)}{2n}},
\qquad
\bar\rho_a=\max\Bigl\{0,\ \frac{u_a}{n_a}-\varepsilon(n_a)\Bigr\},
\label{eq:lcb}
\end{equation}
with $\bar\rho_a=0$ if $n_a=0$. The first quantity, $\varepsilon(n)$, is a margin of error for an empirical frequency computed from $n$ observations. By Hoeffding's inequality, such a frequency exceeds the true probability by more than $\varepsilon$ with probability at most $e^{-2n\varepsilon^2}$, and $\varepsilon(n)$ is the margin for which this probability equals $\delta/(M\,n(n+1))$. Summing over the $M$ actions and over all possible numbers of observations, with $\sum_{n\ge1}1/(n(n+1))=1$, shows that, with probability at least $1-\delta$, no empirical frequency exceeds its true value by more than its margin. The factor $M$ makes the bound hold for all actions simultaneously, and the factor $n(n+1)$ makes it hold whatever the number of observations, which may itself be random. The margin decreases as $\sqrt{\ln n/n}$. The second quantity, $\bar\rho_a$, is the empirical availability $u_a/n_a$ lowered by this margin and clipped at $0$. It is a pessimistic estimate, which lies below the historical availability $\rho^0_a$ for all actions simultaneously with probability at least $1-\delta$. The \emph{data-driven robust model} is the robust SAS-MDP with nominal availabilities $\bar\rho$, pessimistic availabilities $\kappa\bar\rho$ and budget $\Gamma$. We write $\bar V^*_\Gamma$ for its robust value and $\bar\pi_\Gamma$ for its decision-list policy (\cref{thm:wellposed}).

The key step is that an agent who follows a decision list can only gain when actions are more available than planned.

\begin{lemma}[More availability never hurts]
\label{lem:hull}
Let $V\in\mathcal B$, $s\notin\D$, and let $\varrho$ be an availability vector on $E(s)$ such that $\varrho\ge\rho^S$ componentwise for some $S\subseteq E(s)$ with $|S|\le\Gamma$. Then
\[
\E_{\avail\sim\Pb_\varrho}\Bigl[\min\Bigl\{\min_{a\in\avail}q_V(s,a),\ f_V(s)\Bigr\}\Bigr]\ \le\ (T_\Gamma V)(s).
\]
\end{lemma}

This allows the true availabilities to take any value in a range, not only the values $\rho_a$ or $\lo_a$.

\begin{theorem}[Data-driven certificate]
\label{thm:datadriven}
Let $\gamma\in(0,1]$. With probability at least $1-\delta$ over the data, the following holds simultaneously for all states $s$ and for all deployment availability processes satisfying \cref{ass:shift}: the expected cost of $\bar\pi_\Gamma$ from $s$ is at most $\bar V^*_\Gamma(s)$.
\end{theorem}

The guarantee covers every shift allowed by \cref{ass:shift}, including shifts that adapt to the agent. $\delta$ answers the question ``how sure are we about the past?'', and $\Gamma$ and $\kappa$ answer the question ``how much worse than the past can the future be?''.

The next result shows that the certificate is not overly pessimistic when the data are abundant. It compares $\bar V^*_\Gamma$ with the \emph{oracle} robust value $V^*_\Gamma$, computed with the true historical availabilities $\rho^0$ and $\lo=\kappa\rho^0$.

\begin{proposition}[Price of finite data]
\label{prop:pricedata}
Let $\gamma<1$, let $m=\max_s|E(s)|$, and let $\bar\varepsilon=\max_a\varepsilon(n_a)$. With probability at least $1-2\delta$,
\[
V^*_\Gamma\ \le\ \bar V^*_\Gamma\ \le\ V^*_\Gamma+\frac{2\,G\,m\,\bar\varepsilon}{1-\gamma}.
\]
\end{proposition}

The data-driven certificate is never better than the oracle one, and its excess decreases as $\sqrt{\ln n/n}$ with $n$ observations of every action.

\emph{In the applications.} In route guidance, $n_a$ is the number of vehicles that reached road $a$, which accumulates quickly on a busy network (\cref{sec:exp-data}).

\section{Learning}
\label{sec:learning}

\Cref{sec:model,sec:theory} assume that costs, transitions and availability probabilities are known. In practice, the availability probabilities are often unknown, and in general SAS-MDPs the transitions may be unknown as well. This section shows how to learn the robust values of \cref{sec:theory} from interaction, in the general model.

The key observation is that availability is observed \emph{for free}. At every visit to a state $s$, the agent sees the whole available set $\avail_t$. This is an observation of the availability of \emph{every} action of $E(s)$, not only of the action the agent takes. Our algorithms exploit this observation in two ways. They estimate the availability probabilities, and they use these estimates to compute the expectation, or the worst case, in the learning target exactly. The existing SAS Q-learning of \citet{boutilier2018sas} instead relies on the single available set that happens to be drawn.

\paragraph{Estimating availability}
For every uncertain action $a$, the algorithm keeps two counters: $n_a$, the number of times the state of $a$ has been visited (each visit is one observation of $a$), and $u_a$, the number of these visits at which $a$ was available. The estimated availability is
\begin{equation}
\hat\rho_a=\frac{u_a+1}{n_a+2},
\label{eq:laplace}
\end{equation}
and the estimated pessimistic availability is $\hat{\lo}_a=\kappa\hat\rho_a$, for a fixed \emph{trust factor} $\kappa\in[0,1]$. The $+1$ and $+2$ in \eqref{eq:laplace} are Laplace's rule of succession. They amount to adding to the data one fictitious observation in which $a$ is available and one in which it is not. Equivalently, $\hat\rho_a$ is the posterior mean of $\rho_a$ under a uniform prior. This correction starts every estimate at the neutral value $1/2$, prevents estimates of exactly $0$ or $1$, which would make the agent ignore an action forever or ignore its risk of failure, and becomes negligible as data accumulate, so that $\hat\rho_a$ approaches the true $\rho_a$.
The trust factor $\kappa$ plays the role of $\lo_a/\rho_a$. It says how much the estimated availabilities may be degraded in the worst case.

In route guidance, $n_a$ counts how often vehicles reached the upstream intersection of road $a$, and $u_a$ how often they found the road open. A connected-vehicle or traffic-management system already records these data, and $\kappa$ encodes how much the operator distrusts them in adverse conditions.

\paragraph{The value of the next state}
Let $Q(s,a)$ be a table of estimated values for the uncertain actions and the wait action. For a state $s$, an availability vector $\varrho$ and a pessimistic vector $\underline\varrho$, define the value of $s$ as the robust operator would compute it from $Q$:
\begin{equation}
\Psi_\Gamma(Q,s;\varrho,\underline\varrho)=\max_{\substack{S\subseteq E(s)\\|S|\le\Gamma}}\ \E_{\avail\sim\Pb_{\varrho^S}}\Bigl[\min\Bigl\{\min_{a\in\avail}Q(s,a),\ Q(s,\wait),\ G\Bigr\}\Bigr]\quad\text{for } s\notin\D,
\label{eq:psi}
\end{equation}
and $\Psi_\Gamma(Q,d)=0$ for $d\in\D$. Here $\varrho^S$ is built from $\varrho$ and $\underline\varrho$ as in \eqref{eq:degraded}. The expectation is computed exactly with the decision-list formula \eqref{eq:decision-list}, and the three terms of the inner minimum are the best available uncertain action, waiting, and bailing.

\paragraph{Expectation or worst case}
The budget $\Gamma$ selects the criterion that the algorithm learns. With $\Gamma=0$, $\Psi_0$ is the expected value of the next state under the estimated law $\hat\rho$, and we call the resulting algorithm \emph{Expected SAS-Q}. With $\Gamma\ge1$, $\Psi_\Gamma$ is the worst case of this expected value over all ways of degrading at most $\Gamma$ actions to $\kappa\hat\rho_a$, and we call the resulting algorithm \emph{Robust SAS-Q}.
In both cases the random available set is averaged out exactly. The difference is that Robust SAS-Q also maximises over the degraded laws, as in the robust operator \eqref{eq:robust-operator}.

\paragraph{The learning target}
After taking action $a_t$ in state $s_t$, paying $c_t$ and reaching $s_{t+1}$, the algorithm forms the target
\begin{equation}
y_t=c_t+\gamma\,\Psi_\Gamma\bigl(Q,s_{t+1};\hat\rho,\kappa\hat\rho\bigr),
\label{eq:target}
\end{equation}
and moves $Q(s_t,a_t)$ a fraction $\eta$ of the way towards it:
\[
Q(s_t,a_t)\ \leftarrow\ Q(s_t,a_t)+\eta\,\bigl(y_t-Q(s_t,a_t)\bigr).
\]
The target is a one-sample estimate of the right-hand side of the robust Bellman equation, made of the observed cost and of the value of the state reached, computed with the current Q-table and availability estimates. The available set $\avail_{t+1}$ observed at $s_{t+1}$ is used to choose the next action and to update the counters, not in the target.

The sampled SAS-Q of \citet{boutilier2018sas} uses instead the target
\[
y^{\mathrm{samp}}_t=c_t+\gamma\min\Bigl\{\min_{a\in\avail_{t+1}}Q(s_{t+1},a),\ Q(s_{t+1},\wait),\ G\Bigr\},
\]
which evaluates the next state with the one available set that happened to be drawn. The target \eqref{eq:target} evaluates it with the probability-weighted value of all the sets that could have been drawn and, for $\Gamma\ge1$, takes the worst case over the budget. \Cref{alg:esq} gives the complete procedure. Besides the availability counters $n_a$ and $u_a$, it keeps for every pair $(s,a)$ the number $n(s,a)$ of updates of $Q(s,a)$ performed so far, and the $n$-th update of a pair uses the step size $\eta_n$.

\begin{algorithm}[t]
\caption{Expected SAS-Q ($\Gamma=0$) and Robust SAS-Q ($\Gamma\ge1$)}
\label{alg:esq}
\begin{algorithmic}[1]
\Require budget $\Gamma$, trust factor $\kappa$, step sizes $\eta_1,\eta_2,\dots$, exploration rate $\varepsilon$
\State $Q\gets0$, and $n(s,a)\gets0$ for all pairs $(s,a)$ \Comment{number of updates of $Q(s,a)$}
\State $n_a\gets0$ and $u_a\gets0$ for all uncertain actions
\State observe $s_0$ and $\avail_0$
\For{$t=0,1,2,\dots$}
  \State $n_a\gets n_a+1$ for $a\in E(s_t)$ \Comment{every action of $s_t$ is observed}
  \State $u_a\gets u_a+1$ for $a\in\avail_t$ \Comment{and these were available}
  \State choose $a_t\in\avail_t\cup\{\wait\}$ $\varepsilon$-greedily with respect to $Q(s_t,\cdot)$
  \State execute $a_t$, observe the cost $c_t$, the next state $s_{t+1}$ and its available set $\avail_{t+1}$
  \State $\hat\rho_a\gets(u_a+1)/(n_a+2)$ for $a\in E(s_{t+1})$ \Comment{Laplace estimate \eqref{eq:laplace}}
  \State $y_t\gets c_t+\gamma\,\Psi_\Gamma\bigl(Q,s_{t+1};\hat\rho,\kappa\hat\rho\bigr)$ \Comment{target \eqref{eq:target}, computed with \eqref{eq:decision-list}}
  \State $n(s_t,a_t)\gets n(s_t,a_t)+1$
  \State $Q(s_t,a_t)\gets Q(s_t,a_t)+\eta_{n(s_t,a_t)}\bigl(y_t-Q(s_t,a_t)\bigr)$
  \If{$s_{t+1}\in\D$} restart from a new initial state \EndIf
\EndFor
\end{algorithmic}
\end{algorithm}

\begin{theorem}[Convergence]
\label{thm:convergence}
Assume that every state is visited infinitely often, that every state-action pair is updated infinitely often, and that the step sizes, indexed by the number of updates of each pair, satisfy $\eta_n\le1$, $\sum_n\eta_n=\infty$ and $\sum_n\eta_n^2<\infty$. Let $Q_0$ take values in $[0,C]$, with $C=\max\{c_{\max},\cw\}+G$. Then, both with known $\rho$ and with the online estimates $\hat\rho$, the Q-table of \cref{alg:esq} converges almost surely to
\[
Q^*_\Gamma(s,a)=c(s,a)+\gamma\sum_{s'}P(s'\mid s,a)\,V^*_\Gamma(s'),
\]
both for discounted costs ($\gamma<1$) and for total costs ($\gamma=1$).
\end{theorem}

Learning recovers the same robust values, decision lists and guarantees as planning with the true model, and estimating availability costs nothing in the limit, because every visit to a state refreshes the estimates of all its actions. Without discounting, two properties of the model replace the contraction. The bail action caps every value, so the Q-table stays bounded, which is usually the delicate part of the analysis of Q-learning for stochastic shortest paths \citep{yu2013boundedness}. Every action costs at least $c_{\min}=\min\{\min_{s,a}c(s,a),\cw\}>0$, which makes the robust value the unique solution of the Bellman equation (\cref{thm:wellposed}).

\begin{proposition}[Same fixed point, lower variance]
\label{prop:variance}
Let $\Gamma=0$ and $\hat\rho=\rho$. Conditionally on $(s_t,a_t,s_{t+1})$, the Expected SAS-Q target is the conditional expectation of the sampled SAS-Q target. Hence both have the same expected update and the same fixed point $Q^*_0$, and
\[
\mathrm{Var}\bigl(y^{\mathrm{exp}}_t\mid s_t,a_t\bigr)=\mathrm{Var}\bigl(y^{\mathrm{samp}}_t\mid s_t,a_t\bigr)-\E\Bigl[\mathrm{Var}\bigl(y^{\mathrm{samp}}_t\mid s_t,a_t,s_{t+1}\bigr)\Bigm| s_t,a_t\Bigr].
\]
\end{proposition}

The expected target removes exactly the noise due to which actions happen to be available at the next state. With deterministic transitions, as on road networks, this is the only source of noise, so that Expected SAS-Q with known availabilities performs noiseless value iteration.

\begin{remark}[Sampled SAS-Q learns the SAS values, not the nominal ones]
\label{rem:sampled}
The fixed point of sampled SAS-Q is $Q^*_0$, the risk-neutral SAS value, and not the Q-function $Q_{\mathrm{nom}}$ of the problem in which every action is always available. The two differ whenever an optimal action has an availability below one.
\end{remark}

One might think that, since every action is eventually observed available, sampled SAS-Q learns the nominal values. But Q-learning averages its targets rather than keeping the best one. At node $u$ of \cref{fig:motivation}, the target is $2$ when the link to $d$ is open (probability $0.7$) and $2+V(u)$ when the agent must wait, so the average target satisfies $V(u)=0.7\cdot2+0.3\cdot(2+V(u))$, whose solution is $V^*_0(u)=2.86$ and not $\Vnom(u)=2$.

\paragraph{Why Robust SAS-Q needs availability estimates}
Robust SAS-Q has no counterpart based on sampled sets only. The data are generated by the nominal law, so averages of sampled targets estimate expectations under that law, whereas the robust target requires an expectation under a degraded law that never generated the data. Once the agent has estimated the law, it can compute this expectation with \eqref{eq:decision-list}. A traveller who has observed that the direct link at $v$ is open $70\%$ of the time can compute what would happen if it were open only $35\%$ of the time.

\subsection{Finite-sample guarantees}
\label{sec:learning-rate}

\Cref{thm:convergence} says that learning succeeds eventually, but not how much data it needs. We now give a non-asymptotic bound. As is standard for such bounds \citep{kearns1999finite,evendar2003learning,wainwright2019stochastic}, we analyse a synchronous version of the algorithm in the generative-model setting, where a simulator can be queried at any state, and we take $\gamma<1$.

\paragraph{Synchronous Expected and Robust SAS-Q}
Let $\mathcal X$ be the set of pairs $(s,a)$ with $s\notin\D$ and $a\in E(s)\cup\{\wait\}$, and $N=|\mathcal X|$. The availabilities are estimated beforehand by the Laplace estimates $\hat\rho$ of \eqref{eq:laplace}, from $n$ independent observations of every uncertain action. Start from $Q_0=0$. At each iteration $k=0,\dots,K-1$, for every pair $(s,a)\in\mathcal X$, draw a next state $s'\sim P(\cdot\mid s,a)$ (with $s'=s$ for the wait action), independently of everything else, and update
\[
Q_{k+1}(s,a)=(1-\eta)\,Q_k(s,a)+\eta\,\Bigl(c(s,a)+\gamma\,\Psi_\Gamma\bigl(Q_k,s';\hat\rho,\kappa\hat\rho\bigr)\Bigr),
\]
with $c(s,\wait)=\cw$ and a constant step size $\eta\in(0,1]$. Each iteration uses one transition sample per pair, so $K$ iterations use $NK$ samples.

\begin{theorem}[Finite-sample bound]
\label{thm:rate}
Let $\gamma<1$, $m=\max_s|E(s)|$, $C=\max\{c_{\max},\cw\}+G$, and $\delta\in(0,1)$. Let $K$ be such that $\ln K\le(1-\gamma)K$, and choose
\[
\eta=\frac{\ln K}{(1-\gamma)K}.
\]
Then, with probability at least $1-2\delta$,
\[
\|Q_K-Q^*_\Gamma\|\le\frac{C}{K}+\frac{\gamma G}{(1-\gamma)^{3/2}}\sqrt{\frac{2\ln K\,\ln(2NK/\delta)}{K}}+\frac{\gamma Gm}{1-\gamma}\Bigl(\sqrt{\frac{\ln(2M/\delta)}{2n}}+\frac{1}{n+2}\Bigr).
\]
\end{theorem}

The three terms are the error due to the initial Q-table, the noise due to sampled transitions, and the error due to estimated availabilities. They decrease as $1/K$, $1/\sqrt K$ and $1/\sqrt n$, up to logarithmic factors. When transitions are deterministic, the second term vanishes, since the target is then a deterministic function of $Q_k$, whereas sampled SAS-Q keeps a noise term of the same size because the sampled available set adds noise to every target (\cref{prop:variance}). The dependence on $1-\gamma$ is not optimal, and sharper analyses of Q-learning \citep{wainwright2019stochastic,li2024qlearning} could be adapted.

The bound on the Q-table translates into a bound on the robust cost of the learned policy.

\begin{corollary}[Performance of the learned policy]
\label{cor:policyloss}
Let $\gamma<1$, let $\tilde Q$ satisfy $\|\tilde Q-Q^*_\Gamma\|\le\varepsilon$, and let $\tilde\pi$ be the decision list that, given $\avail_t$, takes the available action with the smallest $\tilde Q(s_t,a)$ if it is smaller than $\min\{\tilde Q(s_t,\wait),G\}$, and otherwise waits or bails, whichever has the smaller value. Then
\[
J^{\tilde\pi}_\Gamma\ \le\ V^*_\Gamma+\frac{2\varepsilon}{1-\gamma}.
\]
\end{corollary}

A Q-table that is accurate to within $\varepsilon$ yields a policy whose guaranteed cost is within $2\varepsilon/(1-\gamma)$ of the best possible. Combining \cref{thm:rate,cor:policyloss}, a policy within $\epsilon$ of the robust optimum is obtained with
\[
K=\tilde O\Bigl(\frac{G^2}{(1-\gamma)^5\,\epsilon^2}\Bigr)\ \text{iterations},
\]
and
\[
n=\tilde O\Bigl(\frac{G^2m^2}{(1-\gamma)^4\,\epsilon^2}\Bigr)\ \text{availability observations per action},
\]
where $\tilde O(\cdot)$ denotes the order of magnitude up to constant and logarithmic factors. For example, $K=\tilde O(1/\epsilon^2)$ means that $K\le c\,\epsilon^{-2}\ln^p(1/\epsilon)$ suffices for some constants $c$ and $p$.
In route guidance, the availability data accumulate passively, since every vehicle that reaches an intersection observes all its roads.

\section{A global budget}
\label{sec:global}

The budget of \cref{sec:model-ambiguity} applies separately to each decision. This rectangularity keeps the model tractable, but it can be conservative. A traveller who crosses ten intersections is protected against one degraded road at each of them, whereas a storm may affect only two or three roads on the whole trip. This section replaces the per-decision protection by a \emph{global budget}, which limits the total number of degradations over an episode. The extension is general. It applies to any SAS-MDP of \cref{sec:model}.

\paragraph{Model}
In addition to the per-decision budget $\Gamma$, let $B\in\{0,1,2,\dots\}$ be a global budget. The adversary's choices must satisfy
\[
|S_t|\le\Gamma\ \text{ at every decision } t,
\qquad
\sum_{t\ge0}|S_t|\le B.
\]
For example, with $\Gamma=1$ and $B=2$, at most one option is degraded at each decision and at most two over the whole episode. The robust cost $J^\pi_{\Gamma,B}(s)$ of a policy $\pi$ is defined as in \eqref{eq:robust-cost}, with the supremum over adversary strategies that satisfy both constraints. Since the adversary has fewer options than under the per-decision budget,
\[
J^\pi_{\Gamma,B}\ \le\ J^\pi_\Gamma\quad\text{for every policy }\pi.
\]

\paragraph{Why the state must be augmented}
The global budget is not rectangular. What the adversary spends at one decision reduces what it can spend later, so the worst case cannot be computed state by state. The standard remedy is to add the \emph{remaining budget} $b\in\{0,\dots,B\}$ to the state. The pair $(s,b)$ evolves as follows. At state $s$ with remaining budget $b$, the adversary degrades a set $S$ with $|S|\le\min\{\Gamma,b\}$, and the next remaining budget is $b-|S|$. A new question then arises, which did not exist under the per-decision budget: does the agent know $b$? The agent observes the available set $\avail_t$, not the set $S_t$ chosen by the adversary, so in general it does not. We treat the two cases separately.

\subsection{Observed budget}

In the first case, the agent observes the degradations, and hence the remaining budget. This is the situation when degradations are announced, for example by warnings that designate the roads at risk of flooding. For $V:\N\times\{0,\dots,B\}\to\R$ with $V(d,b)=0$ on $\D$, define
\[
q_V(s,a;b)=c(s,a)+\gamma\sum_{s'}P(s'\mid s,a)\,V(s',b),
\]
\[
f_V(s;b)=\min\bigl\{\cw+\gamma V(s,b),\ G\bigr\},
\]
and the operator
\begin{equation}
(T_{\Gamma,B}V)(s,b)=\max_{\substack{S\subseteq E(s)\\|S|\le\min\{\Gamma,b\}}}\ \E_{\avail\sim\Pb_{\rho^S}}\Bigl[\min\Bigl\{\min_{a\in\avail}q_V\bigl(s,a;b-|S|\bigr),\ f_V\bigl(s;b-|S|\bigr)\Bigr\}\Bigr].
\label{eq:global-operator}
\end{equation}
It is the operator \eqref{eq:robust-operator}, in which the continuation values depend on the budget left after the adversary's move. We write $V^*_{\Gamma,B}$ for its fixed point.

\begin{theorem}[Global budget, observed]
\label{thm:global}
Let $\gamma\in(0,1]$.
\begin{enumerate}[label=(\roman*),leftmargin=*,itemsep=1pt]
\item $T_{\Gamma,B}$ has a unique fixed point $V^*_{\Gamma,B}$. It can be computed layer by layer, for $b=0,1,\dots,B$, since the layer $b$ depends only on the layers $b'\le b$. Each layer is a robust SAS problem of the form \eqref{eq:robust-operator}.
\item $V^*_{\Gamma,B}(s,B)$ is the optimal robust cost from $s$ under the global budget when the agent observes the remaining budget. The optimal policy is a decision list on the augmented state: the ranking of the actions at $s$ depends on $s$ and on the remaining budget.
\item The values are ordered as
\[
V^*_0(s)=V^*_{\Gamma,0}(s,0)\ \le\ V^*_{\Gamma,B}(s,B)\ \le\ V^*_{\Gamma,B+1}(s,B+1)\ \le\ V^*_\Gamma(s).
\]
\item If $\gamma<1$ and $\Gamma\ge1$, then
\[
V^*_\Gamma(s)-\gamma^{\lfloor B/\Gamma\rfloor}\,G\ \le\ V^*_{\Gamma,B}(s,B)\ \le\ V^*_\Gamma(s),
\]
so the global-budget value converges to the per-decision value as $B\to\infty$.
\end{enumerate}
\end{theorem}

With a known remaining budget, the problem is solved exactly by dynamic programming on $B+1$ copies of the state space, and the optimal ranking also depends on the budget left. The global criterion lies between the risk-neutral one ($B=0$) and the per-decision one ($B\to\infty$), and the gap closes geometrically in $B$ when $\gamma<1$.

\subsection{Unobserved budget}

In the second case, the agent does not observe the degradations. Its policy can then depend only on what it sees, the states and the available sets. Computing the optimal policy of this game with imperfect information is hard in general, because the agent would have to reason about the budget the adversary may have left. We do not attempt it. Instead, we show that the worst-case cost of any \emph{given} decision list can be computed exactly, which provides certificates, and that the observed case of \cref{thm:global} bounds what any policy can achieve.

For a decision list $\pi$, write $a^\pi=\pi(s,\avail)$ for the action it takes at $s$ when the available set is $\avail$. Define the adversary's Bellman equation on the augmented state:
\begin{equation}
W(s,b)=\max_{\substack{S\subseteq E(s)\\|S|\le\min\{\Gamma,b\}}}\ \E_{\avail\sim\Pb_{\rho^S}}\Bigl[\,c(s,a^\pi)+\gamma\sum_{s'}P(s'\mid s,a^\pi)\,W\bigl(s',b-|S|\bigr)\Bigr],
\label{eq:global-eval}
\end{equation}
with $W(d,b)=0$ on $\D$, where waiting keeps the state and bailing costs $G$ and ends the episode.

\begin{proposition}[Global budget, unobserved: certificates]
\label{prop:globalcert}
Let $\gamma\in(0,1]$, and let $\pi$ be a decision list with $J^\pi_\Gamma(s)<\infty$ for all $s$, for example $\pi=\pi_\Gamma$.
\begin{enumerate}[label=(\roman*),leftmargin=*,itemsep=1pt]
\item Value iteration on \eqref{eq:global-eval}, started from $W=0$ and performed layer by layer, converges to $W^\pi$, and $J^\pi_{\Gamma,B}(s)=W^\pi(s,B)$.
\item Let $V^{\mathrm{unobs}}_{\Gamma,B}(s)$ be the optimal robust cost under the global budget for policies that do not observe the remaining budget. For every such decision list $\pi$,
\[
V^*_{\Gamma,B}(s,B)\ \le\ V^{\mathrm{unobs}}_{\Gamma,B}(s)\ \le\ J^\pi_{\Gamma,B}(s)\ \le\ J^\pi_\Gamma(s).
\]
In particular, for $\pi=\pi_\Gamma$, the last term equals $V^*_\Gamma(s)$.
\end{enumerate}
\end{proposition}

Once a ranking is fixed, an adversary with a global budget faces an ordinary Markov decision problem on the augmented state, and its value is a certificate for the ranking. In practice, one computes the certificates of a few candidate rankings and keeps the best, and the observed-budget value bounds what could still be gained.

\emph{In the applications.} On Sioux Falls, these certificates are $20$ to $26\%$ smaller than the per-decision certificate for two or three degraded roads per trip (\cref{sec:exp-data}).

\section{Experiments}
\label{sec:experiments}

The experiments illustrate the general results of \cref{sec:theory,sec:learning,sec:global} on road route guidance and evacuation. They check that robust values capture the preference for flexible states predicted by \cref{thm:monotone} (\cref{sec:exp-structure}), measure what robust policies gain when availability is worse than estimated and what they cost when it is not (\cref{sec:exp-apps}), test the learning algorithms (\cref{sec:exp-learning}), and assess how conservative the data-driven and global-budget certificates are (\cref{sec:exp-data}).

\subsection{Setup}
\label{sec:exp-setup}

The protocol separates the \emph{planning} model, which every policy uses to compute its ranking, from the \emph{evaluation} model, which generates the failures the policy actually faces. States are the nodes of a network, uncertain actions are its links, and transitions are deterministic. Unless stated otherwise, every link is available at each visit independently with probability $\rho_a$, and availability is redrawn at every visit, including after waiting. Episodes are cut after 500 steps and then counted as stranded with cost $G$, which never happens for the SAS policies.

\paragraph{Policies}
All policies except the first are decision lists that rank the available links by $c(s,a)+V(h(a))$ and differ only in the value function $V$. The \emph{rigid shortest path} follows the nominal shortest path and waits when its next link is unavailable, bailing after 10 consecutive waits. \emph{Optimistic re-planning} uses $V=\Vnom$, the free-space assumption of CTP heuristics \citep{eyerich2010ctp} adapted to redrawn availability. The \emph{SAS risk-neutral} policy uses $V^*_0$, the optimum of \citet{boutilier2018sas} for the nominal law, and the \emph{robust SAS} policies use $V^*_\Gamma$ with $\Gamma\in\{1,2\}$ and $\lo=0.5\rho$. The first two represent current practice, a precomputed route and a navigation system that re-plans on the open links but assumes that everything downstream will be open.

\paragraph{Stress scenarios and metrics}
The planners see only the nominal law. In the \emph{degraded} scenario, every link's availability is multiplied by $0.6$, as on a day of bad weather over the whole region. In the \emph{regional disruption} scenario, a centre node is drawn in each episode, and the links incident to it or to its neighbours keep $30\%$ of their availability for the whole episode, as for a storm cell or a flooded district whose location is unknown in advance. Failures are then spatially correlated, which violates PDA. We report the mean cost with its 95\% confidence interval, the conditional value-at-risk at level $0.95$ \citep{rockafellar2000cvar}, denoted CVaR$_{0.95}$, which is the mean of the worst 5\% of episodes, and the percentage of stranded episodes, over 3{,}000 episodes per policy, scenario and instance.

\paragraph{Instances}
The \emph{grid} instance is a $10\times10$ grid with unit costs, $\rho=0.8$, the destination at a corner, $\cw=1$ and $G=40$. The \emph{Sioux Falls road guidance} instances use the Sioux Falls network \citep{leblanc1975siouxfalls} of the Transportation Networks for Research collection \citep{tntp}, with 24 nodes and 76 directed links, and link costs equal to free-flow times in minutes. Each road receives an availability drawn once from $\mathcal{U}(0.70,0.95)$, shared by both directions. Waiting costs $5$ minutes and abandoning costs $120$ minutes. The destinations are nodes 10, 15 and 20, with all other nodes as origins. The \emph{Sioux Falls evacuation} instance uses origins in a central hazard zone $\{10,11,15,16,17\}$ and shelters at the peripheral nodes $\{1,13,20\}$. In its stress scenarios, links touching the zone keep $40\%$ of their availability, possibly with all other links degraded by the factor $0.6$. Sioux Falls has heterogeneous link times and node degrees between 2 and 5, so that alternatives exist but are unevenly spread, and evacuation concentrates the hazard where the origins are, which is when availability estimates are most likely to be optimistic.

\subsection{Structure of robust values}
\label{sec:exp-structure}

\begin{figure}[t]
\centering
\includegraphics[width=\linewidth]{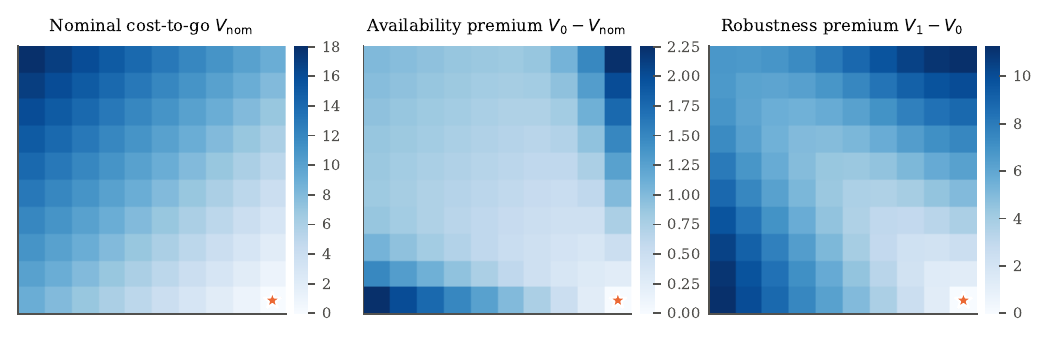}
\caption{Value functions on the $10\times10$ grid (destination $\star$ at the bottom-right corner, $\rho=0.8$, $\lo=0.4$). Left: nominal distance. Middle: the extra expected cost caused by stochastic availability, which is largest along the boundary, where nodes have a single good exit. Right: the additional worst-case cost under budget $\Gamma=1$, which again penalises the boundary and the far corner.}
\label{fig:grid}
\end{figure}

\Cref{fig:grid} shows the effect predicted by \cref{thm:monotone} on the grid. Among the nodes at Manhattan distance $8$ from the destination, the availability premium $V^*_0-\Vnom$ is $2.0$ on the boundary and $0.77$ in the interior on average, and the robustness premium $V^*_1-V^*_0$ is $10.0$ against $6.1$. With equal link costs, the three SAS criteria produce the same rankings and coincide in simulation.

\begin{figure}[t]
\centering
\includegraphics[width=0.52\linewidth]{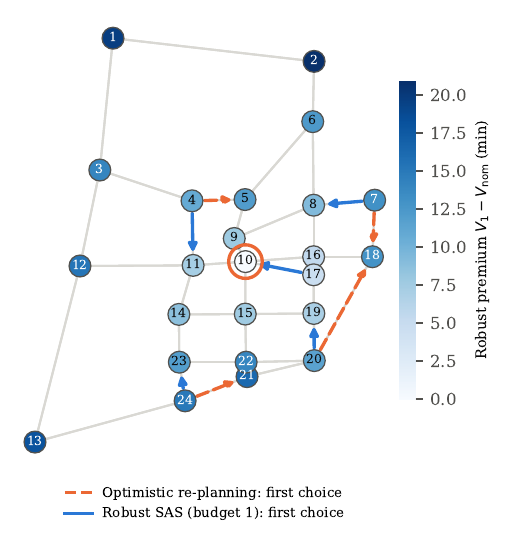}
\caption{Sioux Falls, destination node 10 (circled). Node colour: robust premium $V^*_1-\Vnom$ in minutes. Arrows: the first-choice link of optimistic re-planning (dashed) and of the robust policy (solid) at the five origins where they differ.}
\label{fig:sioux}
\end{figure}

\Cref{fig:sioux} shows the same effect on Sioux Falls. For destination 10, the robust policy changes the first choice at five of the 23 origins and steers away from links whose downstream node has few reliable alternatives. From node 4 it heads to node 11, which has four outgoing roads, instead of node 5, which has three, and from node 7 it heads to node 8 instead of node 18 for the same reason. From node 17 it takes the direct road to the destination instead of passing through node 16. From nodes 20 and 24 the alternatives have the same number of roads, and the robust choice goes to the neighbour whose roads towards the destination are more reliable, for instance node 19, whose two roads are open $94\%$ and $88\%$ of the time, rather than node 18, whose road is open $74\%$ of the time. The robustness premium grows with distance but also, at equal distance, with the scarcity of reliable alternatives.

\subsection{Road guidance and evacuation}
\label{sec:exp-apps}

\begin{table}[t]
\centering
\caption{Sioux Falls route guidance: cost in minutes, mean with 95\% CI, CVaR$_{0.95}$, and stranded episodes (\%). 9{,}000 episodes per cell (3 destinations $\times$ 3{,}000). Bold: best in column.}
\label{tab:sioux}
\resizebox{\linewidth}{!}{\begin{tabular}{lrrrrrrrrr}
\toprule
 & \multicolumn{3}{c}{Nominal availability} & \multicolumn{3}{c}{Degraded availability} & \multicolumn{3}{c}{Regional disruption} \\
\cmidrule(lr){2-4}\cmidrule(lr){5-7}\cmidrule(lr){8-10}
Policy & Mean & CVaR & Str.\,\% & Mean & CVaR & Str.\,\% & Mean & CVaR & Str.\,\% \\
\midrule
Rigid shortest path & 13.5\,$\pm$0.2 & 32.7 & 0.0 & 25.1\,$\pm$0.4 & 71.2 & 0.2 & 27.7\,$\pm$0.7 & 155.5 & 3.5 \\
Optimistic re-planning & 12.8\,$\pm$0.1 & 30.2 & 0.0 & 23.2\,$\pm$0.3 & 67.7 & 0.0 & 21.5\,$\pm$0.4 & 91.0 & 0.0 \\
SAS risk-neutral & \textbf{12.7\,$\pm$0.1} & 29.2 & 0.0 & 22.4\,$\pm$0.3 & 62.3 & 0.0 & 21.0\,$\pm$0.4 & 86.8 & 0.0 \\
Robust SAS, budget 1 & 13.1\,$\pm$0.1 & \textbf{28.8} & 0.0 & \textbf{21.5\,$\pm$0.3} & \textbf{56.7} & 0.0 & \textbf{20.2\,$\pm$0.4} & \textbf{73.4} & 0.0 \\
Robust SAS, budget 2 & 13.1\,$\pm$0.1 & 29.6 & 0.0 & 21.5\,$\pm$0.3 & 57.2 & 0.0 & 20.5\,$\pm$0.4 & 76.0 & 0.0 \\
\bottomrule
\end{tabular}}
\end{table}

\begin{table}[t]
\centering
\caption{Sioux Falls evacuation from the central hazard zone to three peripheral shelters (minutes). 3{,}000 episodes per cell.}
\label{tab:evac}
\resizebox{\linewidth}{!}{\begin{tabular}{lrrrrrrrrr}
\toprule
 & \multicolumn{3}{c}{Nominal availability} & \multicolumn{3}{c}{Hazard in zone} & \multicolumn{3}{c}{Hazard + degraded network} \\
\cmidrule(lr){2-4}\cmidrule(lr){5-7}\cmidrule(lr){8-10}
Policy & Mean & CVaR & Str.\,\% & Mean & CVaR & Str.\,\% & Mean & CVaR & Str.\,\% \\
\midrule
Rigid shortest path & 11.0\,$\pm$0.2 & 24.3 & 0.0 & 23.6\,$\pm$0.9 & 100.4 & 1.8 & 28.2\,$\pm$0.9 & 107.2 & 1.9 \\
Optimistic re-planning & 10.1\,$\pm$0.2 & 21.6 & 0.0 & 18.4\,$\pm$0.4 & 55.0 & 0.0 & 24.3\,$\pm$0.6 & 71.9 & 0.0 \\
SAS risk-neutral & \textbf{9.9\,$\pm$0.1} & 18.8 & 0.0 & 16.4\,$\pm$0.3 & 45.1 & 0.0 & 22.6\,$\pm$0.5 & 66.7 & 0.0 \\
Robust SAS, budget 1 & 10.2\,$\pm$0.1 & \textbf{18.8} & 0.0 & 16.7\,$\pm$0.3 & \textbf{42.2} & 0.0 & 21.6\,$\pm$0.5 & 56.7 & 0.0 \\
Robust SAS, budget 2 & 10.2\,$\pm$0.1 & 19.0 & 0.0 & \textbf{15.9\,$\pm$0.3} & 42.3 & 0.0 & \textbf{20.5\,$\pm$0.4} & \textbf{53.0} & 0.0 \\
\bottomrule
\end{tabular}}
\end{table}

\begin{figure}[t]
\centering
\includegraphics[width=0.8\linewidth]{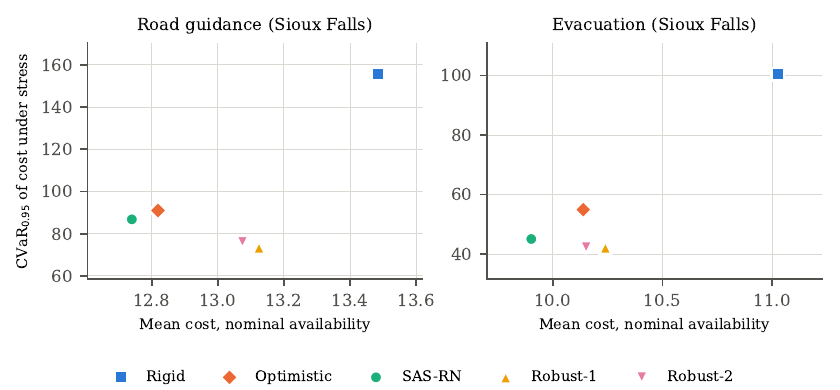}
\caption{Nominal mean cost versus tail cost (CVaR$_{0.95}$) under stress (regional disruption for road guidance, hazard in zone for evacuation). Lower-left is better.}
\label{fig:tradeoff}
\end{figure}

\Cref{tab:sioux,tab:evac} and \cref{fig:tradeoff} summarise the two applications. In road guidance, the risk-neutral SAS policy is best under nominal availability, as it must be, and the robust policies pay about $0.4$ minutes ($+3\%$). Under degraded availability, the robust policy with $\Gamma=1$ has the lowest mean ($21.5$ minutes, against $22.4$ for the risk-neutral policy and $23.2$ for optimistic re-planning) and the lowest CVaR ($56.7$, against $62.3$ and $67.7$). Under regional disruption, which also violates independence, its CVaR is $73.4$, that is $15\%$ below the risk-neutral policy and $19\%$ below optimistic re-planning. The rigid shortest path is worst throughout and strands $3.5\%$ of travellers under regional disruption.

In evacuation, with the hazard in the zone, the robust policies reduce the CVaR from $45.1$ (risk-neutral) and $55.0$ (optimistic re-planning) to $42.2$. When the rest of the network is also degraded, $\Gamma=2$ reduces the mean from $22.6$ to $20.5$ minutes and the CVaR from $66.7$ to $53.0$, a reduction of $21\%$ against the risk-neutral policy and $26\%$ against optimistic re-planning, for a nominal premium of $0.3$ minutes.

Across both applications the ordering is the same. Rigid execution is worst, re-planning helps most, accounting for availability helps further, and robustness reduces the tail under stress at a small nominal price. On the grid, where all nodes have similar alternatives, the robust ranking adds nothing, which is consistent with \cref{thm:monotone}. Robustness pays on networks like Sioux Falls, where alternatives exist but are unevenly distributed. Finally, \cref{prop:certificate}(ii) bounds the nominal price of robustness by $V^*_1-V^*_0$, on average $10.6$ minutes over the Sioux Falls origins, whereas the realised price is $0.4$ minutes. The bound is informative as a guarantee, not as a prediction.

\subsection{Learning}
\label{sec:exp-learning}

\begin{figure}[t]
\centering
\includegraphics[width=0.55\linewidth]{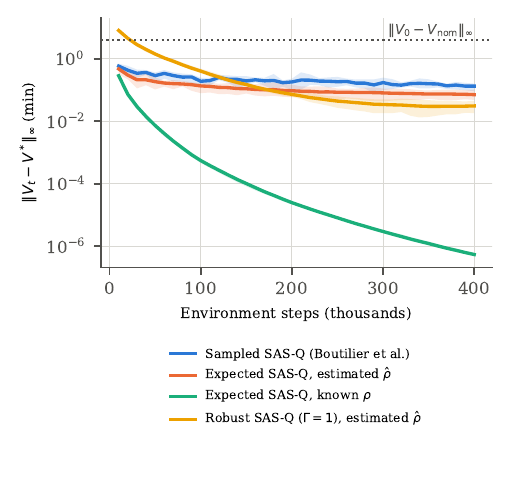}
\caption{Learning on Sioux Falls (destination 10): sup-norm error of the learned values to the fixed point of each method's operator ($V^*_0$ for the risk-neutral methods, $V^*_1$ for Robust SAS-Q). Mean over 10 seeds, band: 10th--90th percentiles. The dotted line is $\|V^*_0-\Vnom\|=4.1$ minutes, the distance between the SAS and nominal values (\cref{rem:sampled}).}
\label{fig:learning}
\end{figure}

We run \cref{alg:esq} on Sioux Falls with destination 10, origins drawn uniformly, $\varepsilon=0.2$, step size $n^{-0.7}$ per state-action pair, $4\times10^5$ environment steps and 10 seeds (\cref{fig:learning}). Sampled SAS-Q converges to $V^*_0$ and not to $\Vnom$, with a final error of $0.13$ minutes while $\|V^*_0-\Vnom\|=4.1$, which confirms \cref{rem:sampled}. Expected SAS-Q with estimated availability halves the final error, to $0.071$ minutes (10th--90th percentiles $0.048$--$0.102$, against $0.092$--$0.160$), as predicted by \cref{prop:variance}, and its remaining error comes from the availability estimates. With known availability, the expected target is noiseless and the error decreases geometrically. Robust SAS-Q converges to $V^*_1$, with a final error of $0.031$. A guidance system that only records which roads were open when vehicles reached them can therefore learn the robust rankings without a model of failures.

\subsection{Certificates from data and global budgets}
\label{sec:exp-data}

We finally illustrate \cref{sec:theory-data,sec:global} on Sioux Falls, with the three destinations, $\Gamma=1$, $\kappa=0.5$ and $\gamma=1$. For the data-driven certificates, we take the availabilities of the instance as the unknown historical availabilities $\rho^0$. For each sample size $n$, we draw $n$ observations of every road, compute the confidence bounds \eqref{eq:lcb} with $\delta=0.05$, solve the data-driven robust model, and compute exactly the worst-case cost of its policy under \cref{ass:shift}, over 40 replications per destination. \Cref{tab:datadriven} shows that the certificate is valid in every replication, as \cref{thm:datadriven} guarantees with probability at least $95\%$. It approaches the oracle value as data accumulate, from $+60\%$ with $100$ observations per road to $+5\%$ with $10{,}000$, consistently with \cref{prop:pricedata}. The policy itself is almost insensitive to the estimation error, since with $100$ observations its true worst-case cost is already within $1\%$ of the oracle value. The confidence bounds make the guarantee conservative, not the decisions.

\begin{table}[t]
\centering
\caption{Data-driven certificates on Sioux Falls ($\Gamma=1$, $\kappa=0.5$, $\delta=0.05$, expected travel time in minutes). $n$: observations per road. Second column: largest gap between the historical availability and its lower confidence bound. ``True worst case'': exact worst-case cost of the data-driven policy under \cref{ass:shift}. ``Valid'': share of replications in which the certificate bounds the true worst case at every origin. Mean over 3 destinations, 23 origins and 40 replications.}
\label{tab:datadriven}
\resizebox{\linewidth}{!}{\begin{tabular}{rcccccc}
\toprule
$n$ & $\max_a(\rho_a-\bar\rho_a)$ & Certificate $\bar V^*_1$ & True worst case $J^{\bar\pi}_1$ & Oracle $V^*_1$ & Nominal cost & Valid \\
\midrule
100 & 0.388 & 37.3 & 23.49 & 23.29 & 13.28 & 100\% \\
300 & 0.231 & 30.3 & 23.38 & 23.29 & 13.20 & 100\% \\
1{,}000 & 0.133 & 26.9 & 23.32 & 23.29 & 13.18 & 100\% \\
3{,}000 & 0.080 & 25.4 & 23.30 & 23.29 & 13.16 & 100\% \\
10{,}000 & 0.045 & 24.4 & 23.29 & 23.29 & 13.15 & 100\% \\
\bottomrule
\end{tabular}
}
\end{table}

\Cref{tab:global} compares, for global budgets $B=0,\dots,6$, the certificates of the risk-neutral ranking $\pi_0$ and of the robust ranking $\pi_1$ (\cref{prop:globalcert}) with the observed-budget value (\cref{thm:global}). Against two or three degraded roads per trip, the certificate of $\pi_1$ is $17.24$ and $18.62$ minutes, which is $26\%$ and $20\%$ smaller than its per-decision certificate of $23.29$ minutes, so the per-decision model is markedly conservative when only a few roads are affected. The best ranking depends on the budget, since the risk-neutral ranking has the better certificate up to $B=3$ and the robust ranking from $B=5$. The best of the two certificates is within $0.4$ minutes of the observed-budget value, which bounds what any policy can guarantee, so simple rankings are nearly optimal here.

\begin{table}[t]
\centering
\caption{Global budget on Sioux Falls ($\Gamma=1$, $\lo=0.5\rho$, expected travel time in minutes). Columns 2 and 3: worst-case cost of a fixed ranking when the adversary may degrade at most one road per decision and at most $B$ roads in total (\cref{prop:globalcert}). Column 4: optimal value when the agent observes the remaining budget (\cref{thm:global}), a lower bound for any policy. Last row: per-decision budget only. Mean over 3 destinations and 23 origins.}
\label{tab:global}
\resizebox{\linewidth}{!}{\begin{tabular}{lccc}
\toprule
Global budget $B$ & Risk-neutral list $\pi_0$ & Robust list $\pi_1$ & Optimal, budget observed \\
\midrule
0 & 12.72 & 13.12 & 12.72 \\
1 & 15.04 & 15.49 & 15.00 \\
2 & 16.87 & 17.24 & 16.79 \\
3 & 18.43 & 18.62 & 18.22 \\
4 & 19.75 & 19.73 & 19.40 \\
5 & 20.89 & 20.61 & 20.35 \\
6 & 21.85 & 21.30 & 21.10 \\
$\infty$ (rectangular) & 27.15 & 23.29 & 23.29 \\
\bottomrule
\end{tabular}
}
\end{table}

\section{Discussion \& Conclusions}
\label{sec:discussion}

\paragraph{Models and contributions}
Stochastic action sets capture a widespread feature of decision problems in infrastructure and beyond: options appear and disappear, and the decision maker sees which ones exist only when it must choose. The robust SAS-MDP adds protection against errors in the availability law itself, with two interpretable parameters, the number $\Gamma$ of options per decision that may be worse than estimated and the pessimistic availability $\lo$. It keeps exact dynamic programming and decision-list policies, and it unifies the risk-neutral model and $N$-$k$-style removal, whose vacuity on sparse networks makes partial degradation the relevant regime. The theory turns the intuition that robust decisions should lead to states with many alternatives into a theorem, provides certificates that remain valid with estimated availabilities, and relaxes rectangularity through a global budget. The learning algorithms exploit the fact that action sets are observed at every visit, and they come with convergence and finite-sample guarantees.

\paragraph{Results and practical implementation}
The simulations separate the planning model from the failures actually faced. Adaptation matters most, accounting for availability improves on optimistic re-planning, and robust policies reduce the tail of the cost distribution when availability is worse than estimated, by up to $15\%$ in route guidance and $21\%$ in evacuation, for a nominal premium of about $3\%$. Because optimal policies are rankings, deployment requires no online optimisation. A guidance or evacuation system can precompute, for every intersection, a ranking of outgoing roads and direct each user to the first open road. The availability estimates can be learned from records that traffic-management systems already collect, and the data-driven certificate gives a guaranteed expected travel time with an explicit confidence level.

\paragraph{Limitations and perspectives}
Several assumptions bound the scope of the results, and each suggests an extension. Availability is redrawn independently at every visit, whereas closures that persist within an episode lead to the Canadian Traveller Problem. Augmenting the state with the closures already observed would connect our model to the CTP and handle the spatial correlation that our regional scenario introduces but the planners ignore. The main ambiguity set is rectangular and therefore conservative. The global budget addresses this, but optimally only when degradations are observed, and optimising over belief-dependent policies in the unobserved case remains open. The finite-sample bound assumes a simulator, synchronous updates and discounting, and its dependence on the discount factor could be sharpened with recent analyses of Q-learning \citep{wainwright2019stochastic,li2024qlearning}. In route guidance, closures and congestion occur together, and combining the robust SAS model with on-time-arrival objectives \citep{samaranayake2012sota,farhi2025r2l} would give policies that are reliable with respect to travel times and robust with respect to closures. Finally, the algorithms are tabular, and since only the learning target changes they combine directly with deep Q-networks and graph neural networks, which we plan to evaluate on city-scale road networks.

In conclusion, robustness to the availability law can be added to stochastic action sets at little computational cost and with interpretable parameters, it preserves the simple policies that make these models deployable, and it cuts the tail of the cost distribution under stress for a small nominal premium.


\renewcommand{\bibfont}{\small}
\bibliographystyle{apalike}
\bibliography{refs}

\appendix

\section{Proofs}
\label{app:proofs}

Throughout, for a law $\Pb$ on subsets of $E(s)$ and $V\in\mathcal B$, write
\[
L_\Pb V(s)=\E_{\avail\sim\Pb}\Bigl[\min\Bigl\{\min_{a\in\avail}q_V(s,a),\ f_V(s)\Bigr\}\Bigr],
\]
so that
\[
T_\Gamma V(s)=\max_{\Pb\in\U_\Gamma(s)}L_\Pb V(s).
\]

\begin{lemma}
\label{lem:basic}
For every $s$ and $\Pb$, the following hold.
\begin{enumerate}[label=(\alph*),itemsep=1pt]
\item $L_\Pb$ is monotone.
\item $|L_\Pb V(s)-L_\Pb V'(s)|\le\gamma\|V-V'\|$.
\item $0\le L_\Pb V(s)\le G$ for $V\in\mathcal B$.
\end{enumerate}
\end{lemma}
\begin{proof}
For fixed $\avail$, the map $V\mapsto\min\{\min_{a\in\avail}q_V(s,a),f_V(s)\}$ is a minimum of finitely many functions of the form $\text{const}+\gamma\sum_{s'}p(s')V(s')$, each monotone and $\gamma$-Lipschitz in sup norm, and the minimum (with the constant $G$) preserves both properties. Expectation over $\avail$ preserves them. For (c), all costs are nonnegative and $V\ge0$, and the bail term caps the minimum at $G$.
\end{proof}

\begin{proof}[Proof of \cref{thm:wellposed}]
(i) A maximum over a finite family of monotone maps is monotone, and by \cref{lem:basic}(c) $T_\Gamma\mathcal B\subseteq\mathcal B$.

\emph{Fixed points.} If $\gamma<1$, a maximum of $\gamma$-Lipschitz maps is $\gamma$-Lipschitz, since
\[
\bigl|\max_iL_iV-\max_iL_iV'\bigr|\le\max_i\bigl|L_iV-L_iV'\bigr|\le\gamma\|V-V'\|,
\]
and Banach's theorem gives a unique fixed point, the limit of value iteration from any start. By (i) this fixed point lies in $\mathcal B$. If $\gamma=1$, write the problem as a stochastic shortest path game in which, at each state, the adversary chooses $S$, nature draws $\avail$, and the agent chooses an action. The agent's stationary policy that always bails terminates in one step against every adversary strategy, so a proper policy exists. Every action costs at least $c_{\min}>0$, so every agent policy that fails to terminate with probability one against some adversary strategy has infinite cost from some state. All choice sets are finite. Under these conditions, \citet{patek1999sspgames} show that the Bellman operator of the game has a unique fixed point and that value iteration converges to it from any starting point. Value iteration from $0$ stays in $\mathcal B$ by (i), so the fixed point lies in $\mathcal B$.

In both cases, let $V\in\mathcal B$ be the fixed point. It remains to show that $V$ is the value of the game, that $\pi_\Gamma$ is optimal, and that $\sigma^*$ is a worst-case adversary. We use $V(s_{t+1})=0$ after termination, and $\mathcal F_t$ for the history up to and including the adversary's choice $S_t$.

\emph{Upper bound.} Fix any adversary strategy $\sigma$, possibly history dependent. At epoch $t$ it chooses a law $\Pb_t\in\U_\Gamma(s_t)$. For every realised set, $\pi_\Gamma$ takes an action that attains the inner minimum in \eqref{eq:robust-operator}, and the expected cost of an action $a$ plus the discounted value of the next state is $q_V(s_t,a)$ for an uncertain action, $\cw+\gamma V(s_t)$ for a wait, and $G$ for a bail. Hence
\[
\E^{\pi_\Gamma,\sigma}\bigl[c_t+\gamma V(s_{t+1})\bigm|\mathcal F_t\bigr]=L_{\Pb_t}V(s_t)\le T_\Gamma V(s_t)=V(s_t).
\]
Iterating $k$ times and using $V\ge0$,
\[
\E^{\pi_\Gamma,\sigma}\Bigl[\sum_{t<k}\gamma^tc_t\Bigr]\le\E^{\pi_\Gamma,\sigma}\Bigl[\sum_{t<k}\gamma^tc_t+\gamma^kV(s_k)\Bigr]\le V(s_0).
\]
Letting $k\to\infty$ (monotone convergence, costs nonnegative) gives $J^{\pi_\Gamma,\sigma}\le V$ for every $\sigma$.

\emph{Lower bound.} Fix any policy $\pi$, possibly history dependent and randomised, and let the adversary follow $\sigma^*$. Whatever action the agent takes in the realised set, the expected cost plus discounted next value is at least the inner minimum in \eqref{eq:robust-operator}. Taking the expectation over $\avail_t\sim\Pb_{\rho^{S^*(s_t)}}$,
\[
\E^{\pi,\sigma^*}\bigl[c_t+\gamma V(s_{t+1})\bigm|\mathcal F_t\bigr]\ge L_{\Pb_{\rho^{S^*(s_t)}}}V(s_t)=T_\Gamma V(s_t)=V(s_t),
\]
and by iteration $\E^{\pi,\sigma^*}\bigl[\sum_{t<k}\gamma^tc_t\bigr]\ge V(s_0)-\gamma^k\,\E^{\pi,\sigma^*}[V(s_k)]$. If $\gamma<1$, the last term is at most $\gamma^kG\to0$. If $\gamma=1$, either $J^{\pi,\sigma^*}(s_0)=\infty$, or the expected number of steps is at most $1+J^{\pi,\sigma^*}(s_0)/c_{\min}<\infty$, in which case the probability $p_k$ of not having terminated by epoch $k$ tends to $0$ and $\E^{\pi,\sigma^*}[V(s_k)]\le Gp_k\to0$. In all cases $J^{\pi,\sigma^*}\ge V$.

\emph{Conclusion.} Combining the two bounds,
\[
\inf_\pi\sup_\sigma J^{\pi,\sigma}\le\sup_\sigma J^{\pi_\Gamma,\sigma}\le V\le\inf_\pi J^{\pi,\sigma^*}\le\sup_\sigma\inf_\pi J^{\pi,\sigma}\le\inf_\pi\sup_\sigma J^{\pi,\sigma},
\]
where the last inequality holds for any two-player problem. All terms are equal, so $V=V^*_\Gamma$, $\pi_\Gamma$ is optimal against every adversary strategy, $\sigma^*$ is a worst-case strategy against every policy, and $(\pi_\Gamma,\sigma^*)$ is a saddle point. This proves (ii), (iii) and (iv). Finally, $\pi_\Gamma$ is a decision list, since at each state it ranks the uncertain actions by $q_{V^*_\Gamma}$, independently of the realised set. The lower bound holds also for policies that observe the degradations $S_t$, so knowing the adversary's choices would not help the agent.
\end{proof}

\begin{proof}[Proof of \cref{prop:core}]
With $\rho\equiv1$ and $\lo\equiv0$, choosing $S$ removes exactly the actions in $S$, so
\[
T_\Gamma V(s)=\min\bigl\{q^{(\Gamma+1)}_V(s),\ \cw+V(s),\ G\bigr\},
\]
where $q^{(\Gamma+1)}_V(s)$ is the $(\Gamma+1)$-th smallest $q_V(s,a)$, and $+\infty$ if $|E(s)|\le\Gamma$.

\emph{Inside $K^*$.} By induction on $j$, a state $s\in K_j\setminus K_{j-1}$ has at least $\Gamma+1$ actions leading into $K_{j-1}$. Whatever $\Gamma$ actions the adversary removes, the agent can move into $K_{j-1}$ at cost at most $c_{\max}$. Hence the agent can force arrival in $\D$ within $r(s)$ moves, and $V^*_\Gamma(s)\le c_{\max}r(s)$. Bailing gives $V^*_\Gamma(s)\le G$.

\emph{Outside $K^*$.} Every $s\notin K^*$ has at most $\Gamma$ actions leading into $K^*$, otherwise $s$ would belong to $K^*$. The adversary strategy that always removes these actions keeps the agent outside $K^*\supseteq\D$ forever. Every policy then either bails (cost at least $G$) or never terminates (infinite cost since $c,\cw>0$). Thus $V^*_\Gamma(s)\ge G$, and bailing gives equality.
\end{proof}

\begin{proof}[Proof of \cref{cor:grid}]
The corner destination has two in-neighbours, each with exactly one link into $\D$, and every other node has none, so $K_1=K_0=\D$.
\end{proof}

\begin{lemma}[Comparison]
\label{lem:comparison}
Let $T,T'$ be monotone self-maps of $\mathcal B$ with $T'V\le TV$ for all $V\in\mathcal B$. Then $\lim_kT'^k0\le\lim_kT^k0$.
\end{lemma}
\begin{proof}
By induction, $T'^k0\le T'T^{k-1}0\le T^k0$, using the monotonicity of $T'$ and the hypothesis.
\end{proof}

\begin{proof}[Proof of \cref{thm:monotone}]
By \cref{thm:wellposed}, $V^*_\Gamma=\lim_kT^k_\Gamma0$ for all $\gamma\in(0,1]$, so by \cref{lem:comparison} it suffices to compare operators pointwise.

\emph{Coupling.} Realise availability by independent uniform variables $U_a$, with $a$ available if and only if $U_a<\varrho_a$. If $\varrho\le\varrho'$ componentwise, every set available under $\varrho$ is contained in the set available under $\varrho'$, and a minimum over a larger set is smaller. Hence $L_{\Pb_{\varrho'}}V\le L_{\Pb_{\varrho}}V$.

(i) $T_0\le T_\Gamma\le T_{\Gamma+1}$ because the feasible families of $S$ are nested. The nominal operator (all actions available) is $L_{\Pb_{\mathbf 1}}$, which is at most $L_{\Pb_\rho}$ by the coupling. Its least fixed point is $\Vnom\wedge G$. Finally, $V^*_{\Gamma}\le G$ by \cref{lem:basic}(c).

(ii) Increasing $\rho_a$ or $\lo_a$ increases every $\rho^S$ componentwise. By the coupling, this decreases each $L_{\Pb_{\rho^S}}$, and hence their maximum.

(iii) Let $E'(s)=E(s)\cup\{e\}$ and $T'$ the corresponding operator. Take any $S'\subseteq E'(s)$ with $|S'|\le\Gamma$ and let $S=S'\setminus\{e\}$, which is feasible for $T_\Gamma$. Under the coupling, the actions of $E(s)$ have the same availability under $\rho^{S'}$ and $\rho^S$, and the agent facing $E'(s)$ has the additional option $e$. Hence
\[
L_{\Pb_{\rho^{S'}}}'V\le L_{\Pb_{\rho^{S}}}V\le T_\Gamma V.
\]
Maximising over $S'$ gives $T'V\le T_\Gamma V$.
\end{proof}

\begin{proof}[Proof of \cref{prop:certificate}]
(i) An availability process that draws $\avail_t$ from a law of $\U_\Gamma(s_t)$ chosen from the history is an adversary strategy $\sigma$. The upper bound in the proof of \cref{thm:wellposed} gives $J^{\pi_\Gamma,\sigma}\le V^*_\Gamma$.

(ii) The nominal law belongs to $\U_\Gamma$ (take $S=\emptyset$), so $J^{\pi_\Gamma}_0\le V^*_\Gamma$. Subtracting $V^*_0$ gives the claim.
\end{proof}

\begin{proof}[Proof of \cref{thm:convergence} for $\gamma<1$]
Write the update as
\[
Q_{t+1}(s,a)=Q_t(s,a)+\eta_t\bigl(H_t(Q_t)(s,a)-Q_t(s,a)+w_t\bigr),
\]
with
\[
H_\varrho(Q)(s,a)=c(s,a)+\gamma\sum_{s'}P(s'\mid s,a)\,\Psi_\Gamma(Q,s';\varrho,\kappa\varrho),
\]
$H_t=H_{\hat\rho_t}$, and $w_t$ the zero-mean noise from sampling $s_{t+1}$. As in \cref{lem:basic}, $Q\mapsto\Psi_\Gamma(Q,s;\varrho,\kappa\varrho)$ is monotone and $1$-Lipschitz in sup norm. So $H_\varrho$ is a $\gamma$-contraction, with fixed point $Q^*_\Gamma$ when $\varrho=\rho$. Its outputs are bounded above by $C=\max\{c_{\max},\cw\}+G$, so the iterates remain bounded and the noise has bounded conditional variance. With known $\rho$, asynchronous stochastic approximation for contractions \citep{tsitsiklis1994async} gives $Q_t\to Q^*_\Gamma$ almost surely.

With estimates, the law of large numbers gives $\hat\rho_t\to\rho$ almost surely, because every action is observed at each visit of its state. For laws on subsets and functions with $|f|\le R$,
\[
\bigl|\E_{\varrho}f-\E_{\varrho'}f\bigr|\le2R\sum_a|\varrho_a-\varrho'_a|,
\]
since the total variation between product measures is at most the sum of the marginal ones. The maximum over $S$ preserves this bound, so $\|H_{\hat\rho_t}(Q)-H_\rho(Q)\|\le\epsilon_t(1+\|Q\|)$ with $\epsilon_t\to0$ almost surely. Stochastic approximation of a contraction with asymptotically vanishing bias converges to the same limit \citep[Sec.~4.3]{bertsekas1996ndp}. Alternatively, the sandwich argument of Step 4 of the proof for $\gamma=1$ below applies verbatim.
\end{proof}

\begin{proof}[Proof of \cref{prop:variance}]
Given $(s_t,a_t,s_{t+1})$, the sampled target is $c_t+\gamma Z$ with
\[
Z=\min\Bigl\{\min_{a\in\avail_{t+1}}Q(s_{t+1},a),\ Q(s_{t+1},\wait),\ G\Bigr\},
\]
and $\avail_{t+1}\sim\Pb_\rho(\cdot\mid s_{t+1})$ is independent of the past. The expected target is $c_t+\gamma\E[Z\mid s_{t+1}]$ by \eqref{eq:decision-list}. The variance identity is the law of total variance. Equal conditional means give equal expected updates and, by \citet{boutilier2018sas} and \cref{thm:convergence}, the common fixed point $Q^*_0$.
\end{proof}

\subsection*{Proofs of the results added on data, rates and global budgets}

We use two elementary facts repeatedly.
\begin{itemize}[leftmargin=*,itemsep=2pt]
\item \emph{Coupling.} If $\varrho\le\varrho'$ componentwise, then $L_{\Pb_{\varrho'}}V\le L_{\Pb_\varrho}V$ (proof of \cref{thm:monotone}).
\item \emph{Sensitivity to availability.} For product laws, the total variation distance satisfies $d_{\mathrm{TV}}(\Pb_\varrho,\Pb_{\varrho'})\le\sum_a|\varrho_a-\varrho'_a|$. For $V\in\mathcal B$ the integrand of $L_\Pb V(s)$ takes values in $[0,G]$, hence
\begin{equation}
\bigl|L_{\Pb_\varrho}V(s)-L_{\Pb_{\varrho'}}V(s)\bigr|\le G\sum_{a\in E(s)}|\varrho_a-\varrho'_a|.
\label{eq:tv}
\end{equation}
\end{itemize}

\begin{proof}[Proof of \cref{lem:hull}]
By the coupling, $\varrho\ge\rho^S$ gives $L_{\Pb_\varrho}V(s)\le L_{\Pb_{\rho^S}}V(s)$, and the right-hand side is one of the terms of the maximum that defines $(T_\Gamma V)(s)$.
\end{proof}

\begin{proof}[Proof of \cref{thm:datadriven}]
\emph{Step 1: the confidence event.} Fix an action $a$. Because availability is redrawn independently at every visit, the successive observations of $a$ form an i.i.d.\ Bernoulli$(\rho^0_a)$ sequence, whatever rule decides when $a$ is observed (optional skipping). Let $\hat p_a(n)$ be the empirical frequency after $n$ observations. By Hoeffding's inequality \citep{hoeffding1963},
\[
\Pb\bigl(\hat p_a(n)-\varepsilon(n)>\rho^0_a\bigr)\le e^{-2n\varepsilon(n)^2}=\frac{\delta}{M\,n(n+1)}.
\]
A union bound over $n\ge1$ and over the $M$ actions, with $\sum_{n\ge1}\frac{1}{n(n+1)}=1$, shows that the event $\mathcal E=\{\bar\rho_a\le\rho^0_a\ \text{for all } a\}$ has probability at least $1-\delta$, whatever the numbers $n_a$ turn out to be.

\emph{Step 2: on $\mathcal E$, every admissible law lies above a law of the data-driven ambiguity set.} Let $\varrho_t$ and $S_t$ be as in \cref{ass:shift}. For $a\in S_t$, $\varrho_{t,a}\ge\kappa\rho^0_a\ge\kappa\bar\rho_a$, and for the other actions, $\varrho_{t,a}\ge\rho^0_a\ge\bar\rho_a$. Hence $\varrho_t\ge\bar\rho^{S_t}$, where $\bar\rho^{S}$ is the degraded vector \eqref{eq:degraded} of the data-driven model.

\emph{Step 3: certificate.} Let $V=\bar V^*_\Gamma$ and $\bar T_\Gamma$ the operator of the data-driven model. The policy $\bar\pi_\Gamma$ attains the inner minimum of \eqref{eq:robust-operator} for every realised set, so, by \cref{lem:hull} applied to the data-driven model,
\[
\E\bigl[c_t+\gamma V(s_{t+1})\bigm|\mathcal F_t\bigr]=L_{\Pb_{\varrho_t}}V(s_t)\le(\bar T_\Gamma V)(s_t)=V(s_t),
\]
with $V(s_{t+1})=0$ after termination. The rest of the proof is that of the upper bound in the proof of \cref{thm:wellposed}, which uses only this inequality and $V\ge0$. Summing over $t<k$, using $V\ge0$ and letting $k\to\infty$ gives an expected cost at most $V(s_0)$. This holds on $\mathcal E$ for every admissible process, which proves the claim.
\end{proof}

\begin{proof}[Proof of \cref{prop:pricedata}]
\emph{Lower bound.} On $\mathcal E$, $\bar\rho\le\rho^0$ and $\kappa\bar\rho\le\kappa\rho^0$, so \cref{thm:monotone}(ii) gives $\bar V^*_\Gamma\ge V^*_\Gamma$.

\emph{Upper bound.} The two-sided version of Step 1 shows that the event $\mathcal E'=\{|\hat p_a(n_a)-\rho^0_a|\le\varepsilon(n_a)\ \text{for all } a\}$ has probability at least $1-2\delta$, and $\mathcal E'\subseteq\mathcal E$. On $\mathcal E'$, $0\le\rho^0_a-\bar\rho_a\le2\varepsilon(n_a)$, including when the bound is clipped at $0$. Since $\kappa\le1$, every degraded vector satisfies $|\bar\rho^S_a-\rho^{0,S}_a|\le2\varepsilon(n_a)$. By \eqref{eq:tv}, and because a maximum of functions that differ by at most $x$ differ by at most $x$,
\[
\|\bar T_\Gamma V-T_\Gamma V\|\le 2G\max_s\sum_{a\in E(s)}\varepsilon(n_a)\le 2Gm\bar\varepsilon
\quad\text{for all } V\in\mathcal B.
\]
Hence
\[
\|\bar V^*_\Gamma-V^*_\Gamma\|\le\|\bar T_\Gamma\bar V^*_\Gamma-\bar T_\Gamma V^*_\Gamma\|+\|\bar T_\Gamma V^*_\Gamma-T_\Gamma V^*_\Gamma\|\le\gamma\|\bar V^*_\Gamma-V^*_\Gamma\|+2Gm\bar\varepsilon,
\]
which gives the claim.
\end{proof}

\begin{proof}[Proof of \cref{thm:convergence} for $\gamma=1$]
Let $\gamma=1$ and $H_\varrho$ be as in the proof for $\gamma<1$.

\emph{Step 1: bounded iterates.} If $Q\ge0$, then $0\le\Psi_\Gamma(Q,s;\varrho,\kappa\varrho)\le G$, because of the minimum with $G$. Hence every target lies in $[0,C]$. Since $Q_0\in[0,C]$ and $\eta_n\le1$, each update is a convex combination of points of $[0,C]$, and by induction $Q_t\in[0,C]$ for all $t$.

\emph{Step 2: unique fixed point.} Let $Q=H_\rho(Q)$ and $V(s)=\Psi_\Gamma(Q,s;\rho,\kappa\rho)$. Then $Q(s,a)=q_V(s,a)$ for $a\in E(s)$ and $Q(s,\wait)=\cw+V(s)$, so that $\min\{Q(s,\wait),G\}=f_V(s)$ and $V=T_\Gamma V$. By \cref{thm:wellposed}(iii), $V=V^*_\Gamma$, and therefore $Q=Q^*_\Gamma$.

\emph{Step 3: known availabilities.} $H_\rho$ is monotone, and $H_\rho(Q)-r\mathbf 1\le H_\rho(Q-r\mathbf 1)\le H_\rho(Q+r\mathbf 1)\le H_\rho(Q)+r\mathbf 1$ for $r\ge0$, since $\min\{x,G\}-r\le\min\{x-r,G\}$ and $\min\{x+r,G\}\le\min\{x,G\}+r$. The noise term is a bounded martingale difference. These are the conditions of the convergence theorem of \citet{tsitsiklis1994async} for monotone mappings with a unique fixed point, under the assumption that the iterates are bounded, which holds by Step 1. Hence $Q_t\to Q^*_\Gamma$ almost surely.

\emph{Step 4: estimated availabilities.} Fix $\epsilon>0$ and write
\[
\rho^{\pm}=\min\{1,\max\{0,\rho\pm\epsilon\}\}.
\]
 Almost surely, $\|\hat\rho_t-\rho\|_\infty\le\epsilon$ for all $t$ large enough. Since $\Psi_\Gamma$ is nonincreasing in both availability vectors (coupling), $H_{\rho^+}\le H_{\hat\rho_t}\le H_{\rho^-}$ from that time on. Steps 1 and 2 apply to $H_{\rho^\pm}$, which have unique fixed points $Q^\pm_\epsilon$. The proof of \citet{tsitsiklis1994async} for monotone mappings bounds the iterates between two deterministic sequences built from the mapping, and the construction only uses upper and lower bounds on the mapping. Run with $H_{\rho^-}$ for the upper sequence and $H_{\rho^+}$ for the lower one, it gives $Q^+_\epsilon\le\liminf_tQ_t\le\limsup_tQ_t\le Q^-_\epsilon$ almost surely. Finally, $Q^\pm_\epsilon$ lie in the compact set $[0,C]^{\mathcal X}$, and $(\varrho,Q)\mapsto H_\varrho(Q)$ is continuous, so every limit point of $Q^\pm_\epsilon$ as $\epsilon\to0$ is a fixed point of $H_\rho$, which is unique. Hence $Q^\pm_\epsilon\to Q^*_\Gamma$, and $Q_t\to Q^*_\Gamma$ almost surely.
\end{proof}

\begin{proof}[Proof of \cref{thm:rate}]
\emph{Step 1: estimation error.} By Hoeffding's inequality and a union bound over the $M$ actions, with probability at least $1-\delta$, $|u_a/n-\rho_a|\le\sqrt{\ln(2M/\delta)/(2n)}$ for all $a$. Moreover $|(u_a+1)/(n+2)-u_a/n|\le1/(n+2)$. Hence $|\hat\rho_a-\rho_a|\le\varepsilon_n$ with $\varepsilon_n=\sqrt{\ln(2M/\delta)/(2n)}+1/(n+2)$. By \eqref{eq:tv}, $\|H_{\hat\rho}Q-H_\rho Q\|\le\gamma Gm\varepsilon_n$ for every $Q\ge0$. Let $\hat Q^*$ be the fixed point of the $\gamma$-contraction $H_{\hat\rho}$. As in the proof of \cref{prop:pricedata},
\[
\|\hat Q^*-Q^*_\Gamma\|\le\frac{\gamma Gm\varepsilon_n}{1-\gamma}.
\]

\emph{Step 2: decomposition.} Let $e_k=Q_k-\hat Q^*$ and $w_k(s,a)=\gamma\bigl(\Psi_\Gamma(Q_k,s')-\E_{s'}[\Psi_\Gamma(Q_k,s')]\bigr)$, where $s'$ is the sample drawn for $(s,a)$ at iteration $k$. As in the proof of \cref{thm:convergence}, $Q_k\in[0,C]$, hence $\Psi_\Gamma\in[0,G]$ and $|w_k|\le\gamma G$. The update reads
\[
e_{k+1}=(1-\eta)e_k+\eta\bigl(H_{\hat\rho}Q_k-H_{\hat\rho}\hat Q^*\bigr)+\eta w_k.
\]
Let $W_0=0$ and $W_{k+1}=(1-\eta)W_k+\eta w_k$, and $D_k=e_k-W_k$. Then $D_{k+1}=(1-\eta)D_k+\eta(H_{\hat\rho}Q_k-H_{\hat\rho}\hat Q^*)$, and by contraction,
\[
\|D_{k+1}\|\le(1-\eta)\|D_k\|+\eta\gamma\bigl(\|D_k\|+\|W_k\|\bigr)=\bigl(1-\eta(1-\gamma)\bigr)\|D_k\|+\eta\gamma\|W_k\|.
\]

\emph{Step 3: noise.} For fixed $k$ and $x\in\mathcal X$, $W_k(x)=\sum_{j<k}\eta(1-\eta)^{k-1-j}w_j(x)$ is a weighted sum of martingale differences bounded by $\gamma G$, with $\sum_j\eta^2(1-\eta)^{2(k-1-j)}\le\eta$. By the Azuma--Hoeffding inequality \citep{azuma1967},
\[
\Pb\bigl(|W_k(x)|\ge\omega\bigr)\le2\exp\Bigl(-\frac{\omega^2}{2\gamma^2G^2\eta}\Bigr).
\]
A union bound over $x\in\mathcal X$ and $k=1,\dots,K$ shows that, with probability at least $1-\delta$, $\max_{k\le K}\|W_k\|\le\omega$, with $\omega=\gamma G\sqrt{2\eta\ln(2NK/\delta)}$.

\emph{Step 4: conclusion.} Unrolling Step 2 with $\|W_k\|\le\omega$ and $D_0=e_0$,
\[
\begin{aligned}
\|e_K\|&\le\|D_K\|+\|W_K\|\le\bigl(1-\eta(1-\gamma)\bigr)^K\|e_0\|+\frac{\gamma\omega}{1-\gamma}+\omega\\
&=\bigl(1-\eta(1-\gamma)\bigr)^K\|e_0\|+\frac{\omega}{1-\gamma}.
\end{aligned}
\]
With $\eta=\ln K/((1-\gamma)K)\le1$, $(1-\eta(1-\gamma))^K\le e^{-\ln K}=1/K$. Since $Q_0=0$ and $\hat Q^*\in[0,C]$, $\|e_0\|\le C$. Substituting $\omega$, and adding the estimation error of Step 1 by the triangle inequality, gives the bound, on the intersection of two events of probability at least $1-\delta$ each.
\end{proof}

\begin{proof}[Proof of \cref{cor:policyloss}]
For a fixed decision list $\pi$, let $T^\pi$ be the operator
\[
(T^\pi V)(s)=\max_{|S|\le\Gamma}\E_{\avail\sim\Pb_{\rho^S}}\Bigl[c\bigl(s,\pi(s,\avail)\bigr)+\gamma\sum_{s'}P\bigl(s'\mid s,\pi(s,\avail)\bigr)V(s')\Bigr],
\]
with the conventions of \eqref{eq:global-eval}. It is a monotone $\gamma$-contraction, and its fixed point is $J^\pi_\Gamma$, since against a fixed $\pi$ the adversary solves a discounted MDP. Fix $s$ and a realised set $\avail$, let $\mathcal O=\avail\cup\{\wait,\bail\}$ and $Q^*_\Gamma(s,\bail)=\tilde Q(s,\bail)=G$. Let $\tilde a=\tilde\pi(s,\avail)$ and $a^*\in\arg\min_{a\in\mathcal O}Q^*_\Gamma(s,a)$. Then
\[
Q^*_\Gamma(s,\tilde a)\le\tilde Q(s,\tilde a)+\varepsilon\le\tilde Q(s,a^*)+\varepsilon\le Q^*_\Gamma(s,a^*)+2\varepsilon.
\]
Taking the expectation over $\avail$ and the maximum over $S$ gives $T^{\tilde\pi}V^*_\Gamma\le T_\Gamma V^*_\Gamma+2\varepsilon=V^*_\Gamma+2\varepsilon$. Hence
\[
J^{\tilde\pi}_\Gamma-V^*_\Gamma=T^{\tilde\pi}J^{\tilde\pi}_\Gamma-T^{\tilde\pi}V^*_\Gamma+T^{\tilde\pi}V^*_\Gamma-V^*_\Gamma\le\gamma\bigl\|\bigl(J^{\tilde\pi}_\Gamma-V^*_\Gamma\bigr)^+\bigr\|+2\varepsilon,
\]
and the positive part of $J^{\tilde\pi}_\Gamma-V^*_\Gamma$ is at most $2\varepsilon/(1-\gamma)$.
\end{proof}

\begin{proof}[Proof of \cref{thm:global}]
Write $V_b=V(\cdot,b)$, and let $\mathcal T_b$ be the map that sends $X:\N\to\R$ to the right-hand side of \eqref{eq:global-operator} at budget $b$, in which the continuation is $X$ when $S=\emptyset$ and $V_{b-|S|}$ when $|S|\ge1$.

(i) For $b=0$, $\mathcal T_0=T_0$. For $b\ge1$, once the layers $b'<b$ are fixed, $\mathcal T_b$ is the Bellman operator of a stochastic shortest path game on $\N$ in which the adversary's choices $|S|\ge1$ end the game with a terminal cost given by the lower layers, which lie in $[0,G]$. Bailing ends the game against every adversary, and every action costs at least $c_{\min}>0$, so a non-terminating policy has infinite cost. As in \cref{thm:wellposed}, $\mathcal T_b$ is a $\gamma$-contraction if $\gamma<1$, and has a unique fixed point to which value iteration converges from any start if $\gamma=1$ \citep{patek1999sspgames}. Induction on $b$ proves (i), with $V_b\in\mathcal B$.

(ii) When the agent observes the adversary's moves, the augmented process on $(s,b)$ is a sequential game with perfect information, and the adversary's choices at different augmented states are unconstrained by each other. It is therefore rectangular on the augmented state, and the upper and lower bounds in the proof of \cref{thm:wellposed} apply verbatim, with $V^*_{\Gamma,B}$ in place of $V^*_\Gamma$ and the continuation layer $b-|S|$ in place of $b$. The greedy policy chooses, after observing $S$ and $\avail$, an action that minimises $q_V(s,a;b-|S|)$ over the available actions, or the fallback, which is a decision list ranked by $q_V(\cdot;b-|S|)$.

(iii) $V_0=V^*_0$ since no degradation is possible. \emph{Monotonicity in $b$.} Assume $V_{b-1}\ge V_{b-2}\ge\dots\ge V_0$. For any $X$, the maximum in $\mathcal T_bX$ runs over a larger family of sets than in $\mathcal T_{b-1}X$, and for $|S|\ge1$ its continuation $V_{b-|S|}$ dominates the continuation $V_{b-1-|S|}$ used by $\mathcal T_{b-1}$. Hence $\mathcal T_bX\ge\mathcal T_{b-1}X$, and \cref{lem:comparison} gives $V_b\ge V_{b-1}$. \emph{Upper bound.} Assume $V_{b'}\le V^*_\Gamma$ for $b'<b$. For $X\le V^*_\Gamma$, all continuations in $\mathcal T_bX$ are at most $V^*_\Gamma$, and the family of sets is contained in that of $T_\Gamma$, so $\mathcal T_bX\le T_\Gamma V^*_\Gamma=V^*_\Gamma$. Value iteration from $0$ therefore stays below $V^*_\Gamma$, and so does its limit $V_b$.

(iv) Let $\Gamma\ge1$ and $b\ge\Gamma$. At the fixed point, using that the continuations satisfy $V_{b-|S|}\ge V_{b-\Gamma}$ for $|S|\le\Gamma$ (by (iii)) and the monotonicity of the integrand in the continuation,
\[
V_b=\mathcal T_bV_b\ \ge\ \max_{|S|\le\Gamma}\E_{\avail\sim\Pb_{\rho^S}}\Bigl[\min\Bigl\{\min_{a\in\avail}q_{V_{b-\Gamma}}(s,a),\ f_{V_{b-\Gamma}}(s)\Bigr\}\Bigr]=(T_\Gamma V_{b-\Gamma})(s).
\]
Iterating $k=\lfloor B/\Gamma\rfloor$ times and using $V_b\ge0$ gives $V_B\ge T_\Gamma^kV_{B-k\Gamma}\ge T_\Gamma^k0$. Since $T_\Gamma$ is a $\gamma$-contraction with fixed point $V^*_\Gamma\in[0,G]$, $\|T_\Gamma^k0-V^*_\Gamma\|\le\gamma^kG$, which gives the lower bound. The upper bound is (iii).
\end{proof}

\begin{proof}[Proof of \cref{prop:globalcert}]
(i) Since $\pi$ depends only on the state and the available set, the adversary faces a Markov decision process with state $(s,b)$, finite action sets (the sets $S$), nonnegative costs that it maximises, and a budget that never increases. Its optimal value from $(s,B)$ is $J^\pi_{\Gamma,B}(s)$ by definition. It is finite because $J^\pi_{\Gamma,B}\le J^\pi_\Gamma<\infty$. For such positive models with finite state and action sets, value iteration from $0$ converges to the optimal value \citep[Sec.~7.2]{puterman1994}. Because the budget never increases, the layers can be solved in the order $b=0,1,\dots,B$.

(ii) A policy that does not use the remaining budget is admissible in the observed game, so the observed value is at most $V^{\mathrm{unobs}}_{\Gamma,B}$. The decision list $\pi$ is admissible in the unobserved game, which gives the second inequality. The third holds because every adversary strategy that satisfies the global budget also satisfies the per-decision budget. Finally $J^{\pi_\Gamma}_\Gamma=V^*_\Gamma$ by \cref{thm:wellposed}.
\end{proof}

\section{Implementation}
\label{app:tables}

\paragraph{Implementation}
All code is in Python with NumPy. Value iteration uses Gauss--Seidel sweeps to tolerance $10^{-9}$, and full convergence takes $0.06$\,s ($\Gamma=0$) and $0.3$\,s ($\Gamma=1,2$) on the grid and $0.006$--$0.045$\,s on Sioux Falls, on one CPU core. Simulation seeds are fixed per instance, and the Sioux Falls data are taken unchanged from the TNTP files. The code, the instances and the scripts that produce all numbers, tables and figures will be made publicly available after acceptance.

\end{document}